\documentclass[11pt,reqno]{amsart}
\usepackage{iftex}
\ifPDFTeX
  \usepackage[T1]{fontenc}
  \usepackage{lmodern}
\fi
\usepackage[a4paper,margin=27mm,headheight=14pt]{geometry}
\usepackage{amsmath,amssymb,amsthm,mathtools}
\usepackage{enumitem}
\usepackage{microtype}
\usepackage[hidelinks,bookmarksnumbered]{hyperref}
\hypersetup{pdftitle={Direct and inverse results on zero-sum subsequences of cross number one},
 pdfauthor={Huijuan Qi}}
\allowdisplaybreaks[2]
\setlist[enumerate,1]{label=\textup{(\roman*)},leftmargin=*,itemsep=3pt}
\numberwithin{equation}{section}
\newtheorem{theorem}{Theorem}[section]
\newtheorem{lemma}[theorem]{Lemma}
\newtheorem{corollary}[theorem]{Corollary}
\newtheorem{proposition}[theorem]{Proposition}
\theoremstyle{definition}
\newtheorem{definition}[theorem]{Definition}
\theoremstyle{remark}
\newtheorem{remark}[theorem]{Remark}
\newcommand{\T}{\mathsf T}
\newcommand{\s}{\mathsf s}
\newcommand{\kk}{\mathsf k}
\newcommand{\vv}{\mathsf v}
\newcommand{\F}{\mathcal F}
\newcommand{\Fp}{\mathbb F_p}
\newcommand{\Z}{\mathbb Z}
\newcommand{\eps}{\varepsilon}
\newcommand{\G}{G_{n,r}}
\DeclareMathOperator{\ord}{ord}
\DeclareMathOperator{\supp}{supp}
\DeclareMathOperator{\lcm}{lcm}
\DeclareMathOperator{\wt}{wt}
\newcommand{\arxiv}[1]{\href{https://arxiv.org/abs/#1}{arXiv:#1}}
\newcommand{\claim}[1]{\par\smallskip\noindent\textit{Claim #1.}\enspace}
\title[Direct and inverse results on cross number one]{Direct and inverse results on zero-sum subsequences of cross number one}
\author{Huijuan Qi}
\address{Shandong University, Qingdao, China}
\date{}
\begin{document}
\begin{abstract}
Let $G$ be a finite abelian group, and let $\T(G)$ be the smallest
integer $t$ such that every sequence over $G$ of length $t$ has a
zero-sum subsequence of cross number one. We prove that
$\T(C_n^2)=4n-3$ for every odd integer $n\ge3$ and that
$\T(C_n^3)=9n-8$ for all sufficiently large odd integers $n$.
In both cases we solve the inverse problem: the extremal sequences
are precisely those supported on four or nine elements,
respectively, each of order $n$ and multiplicity $n-1$, whose
support admits no nonconstant zero sum of length $n$. We give an
explicit description in rank two and prove a stability result in rank three. For every finite abelian group of
rank $r$ and exponent $n$, we obtain
$\T(G)\le\binom{2r}{r}(n-1)+1$.
Finally, for each fixed $r$, the normalized constants $\T(C_n^r)/n$
and $\s(C_n^r)/n$ have the same upper limit, where $\s(C_n^r)$ denotes the
Erd\H{o}s--Ginzburg--Ziv constant of $C_n^r$.
\end{abstract}
\maketitle

\section{Introduction and main results}

Let $G$ be a finite abelian group written additively, and let $n=\exp(G)$.
Let $C_n$ denote a cyclic group of order $n$, and write $C_n^r$ for
the direct sum of $r$ copies of $C_n$.
A sequence $S=g_1\cdot\ldots\cdot g_\ell$ over $G$ is a zero-sum
sequence if $g_1+\cdots+g_\ell=0$. The Erd\H{o}s--Ginzburg--Ziv
constant $\s(G)$ is the smallest positive integer $t$ such that every
sequence over $G$ of length $t$ has a zero-sum subsequence of length $n$.
The theorem of Erd\H{o}s, Ginzburg and Ziv gives $\s(C_n)=2n-1$
\cite{EGZ}. The multidimensional problem was studied by Harborth
\cite{Harborth}, and Alon and Dubiner \cite{AD} proved a bound
linear in the exponent for every fixed rank. More precise bounds
and constructions connect the problem with finite geometry;
see, for example, \cite{Edel,Elsholtz}. General accounts of
zero-sum theory and its arithmetic applications are given in
\cite{GG,GHK}.

The corresponding inverse problem asks for the sequences of length
$\s(G)-1$ having no zero-sum subsequence of length $n$. Such a
description identifies the obstructions at the sharp threshold and
can also guide the study of sequences slightly below that threshold.
For $G=C_n^2$, the direct problem was settled by Reiher \cite{Reiher};
the inverse problem is closely related to Property D and the work
of Schmid \cite{Schmid} and Liu \cite{Liu}. Han and Zhang
\cite{HZ2} proved that $\s(C_n^3)=9n-8$ for all sufficiently
large odd $n$ and determined the corresponding extremal sequences.
Their work \cite{HZ,HZ1} also gives bounds and asymptotic results
in general rank. These direct and inverse results will be used
for the ordinary prescribed-length problem below.

For a sequence $S=g_1\cdot\ldots\cdot g_\ell$ over $G$, its
\emph{cross number} is
\[
                    \kk(S)=\sum_{i=1}^{\ell}\frac1{\ord(g_i)}.
\]
This quantity records the orders of individual terms and arises
in the arithmetic of factorizations \cite{GHK}. Lemke and
Kleitman \cite{LK} studied zero-sum subsequences of cross number
at most one in cyclic groups. Geroldinger \cite{Geroldinger1993}
proved that every sequence of length $|G|$ over a finite abelian
group $G$ has a nonempty zero-sum subsequence of cross number at
most one. For fixed rank, Girard \cite{Girard2012} obtained an
upper bound linear in the exponent for the length forcing such
a subsequence. Requiring the cross number to equal one gives a
different problem: such a subsequence need not follow from a
bound on its cross number alone.

Let $\T(G)$ be the smallest positive integer $t$ such that every
sequence over $G$ of length $t$ has a zero-sum subsequence $U$
with $\kk(U)=1$.
If all terms of a sequence over $C_n^r$ have order $n$, then
cross number one is equivalent to length $n$. For arbitrary
sequences the two conditions differ: an $n$-term zero sum may
have cross number greater than one, while terms of smaller
order may form a zero sum of cross number one and length less
than $n$. Thus determining $\T(C_n^r)$ and its extremal
sequences requires control of terms whose orders are proper
divisors of $n$.

Gao, Hui, Jiang, Li and Wang \cite{GHJLW} introduced $\T(G)$ and
proved that $\T(C_p^r)=\s(C_p^r)$ for every odd prime $p$, whereas
$\T(C_2^r)=2^r$. They also proved that
$\T(C_{pq}^2)=4pq-3$ for any two odd primes $p$ and $q$, possibly
equal, and that $\T(C_{pq}^3)=9pq-8$ for $p,q\in\{3,5\}$.
They proposed the following conjecture
\cite[Conjecture 6.5]{GHJLW}.
\begin{quote}
\itshape If $n$ is odd, then $\T(C_n^r)=\s(C_n^r)$ for every
positive integer $r$.
\end{quote}
Gao and Mu \cite{GM} determined $\T(C_n)$ for every $n$: its
value is $2n-1$ for odd $n$ and $3n/2-1$ for even $n$.
The restriction to odd exponents in the conjecture is therefore
necessary already in rank one.

We prove the conjecture in rank two and for all sufficiently
large odd exponents in rank three, and solve the corresponding
inverse problems. Following Han and Zhang \cite{HZ1,HZ2}, a
subset $B$ of $C_n^r$ is called \emph{$n$-hollow} if every
zero-sum sequence of length $n$ over $B$ is constant. In other
words, whenever $b_1,\ldots,b_n\in B$ satisfy
\[
                         b_1+\cdots+b_n=0,
\]
we have $b_1=\cdots=b_n$. Repetitions are allowed. Equivalently,
the sequence $\prod_{b\in B}b^{n-1}$ has no zero-sum subsequence
of length $n$.

\begin{theorem}\label{thm:main}
Let $n\ge 3$ be an odd integer. Suppose that either
\begin{enumerate}
\item $r=2$ and $c=4$, or
\item $r=3$, $c=9$ and $n$ is sufficiently large.
\end{enumerate}
Then
\[
                    \T(C_n^r)=\s(C_n^r)=c(n-1)+1.
\]
Moreover, a sequence $S$ over $C_n^r$ of length $c(n-1)$ has no zero-sum subsequence of cross number one if and only if
\[
                   S=\prod_{b\in B}b^{n-1},
\]
where $B$ is an $n$-hollow subset of $C_n^r$ of cardinality $c$ and $\ord(b)=n$ for every $b\in B$.
\end{theorem}

Thus the extremal sequences for $\T(C_n^r)$ in these cases are
precisely the extremal sequences for $\s(C_n^r)$ whose terms all
have order $n$. In particular, the inverse theorem excludes every term
whose order is smaller than $n$.
Corollary~\ref{cor:plane} gives an explicit description of the
four elements in rank two, using Schmid's theorem \cite{Schmid}
and Property D \cite[Corollary 1.4]{Liu}.
Proposition~\ref{prop:translate} counts the translates of an
$n$-hollow set $B$ of cardinality $c$ which consist entirely of
elements of order $n$: their number is
\[
                         n^r\prod_{p\mid n}(1-c/p^r).
\]
Here and throughout the introduction, $p$ runs through the distinct
prime divisors of $n$.

The rank-three argument also gives a stability statement. If $n$
is sufficiently large and odd, and $S$ is a sequence over $C_n^3$
of length at least $8.994n$ having no zero-sum subsequence of cross
number one, then there is an $n$-hollow set $B$ of nine elements
of order $n$ such that
\[
                  \sum_{x\notin B}\vv_x(S)\le9(n-1)-|S|.
\]
Here $\vv_x(S)$ denotes the multiplicity of $x$ in $S$.
This is Proposition~\ref{prop:stable}. The number of terms
outside $B$ is bounded by the deficit from the extremal length;
the exact inverse theorem follows when this deficit is zero.

We next obtain upper bounds without restrictions on the prime
divisors of the exponent. For a positive integer $r$ and an
integer $n\ge2$, put
\[
 A_r(n)=\max_{p\mid n}\frac{\s(C_p^r)-1}{p-1},
 \qquad H(n)=\sum_{p\mid n}\frac1p.
\]
The following result transfers normalized prime bounds to
arbitrary finite abelian groups.

\begin{theorem}\label{thm:uniform}
Let $r\ge1$ and let $G$ be a finite abelian group of rank at most $r$ and exponent $n\ge 2$. Then
\begin{equation}\label{eq:global}
                    \T(G)\le \binom{2r}{r}(n-1)+1.
\end{equation}
If $r\ge 3$, then
\begin{equation}\label{eq:small}
                    \T(G)\le (1+10^{-8})A_r(n)(n-1)+1.
\end{equation}
The factor $1+10^{-8}$ in \eqref{eq:small} can be replaced by $1$ if
$\sum_{p\mid n,\,p>2}1/p\le 1$. For every $r\ge 1$, the bound
$\T(G)\le A_r(n)(n-1)+1$ holds if $H(n)\le 1$.
\end{theorem}

The first bound has an explicit coefficient depending only on
the rank. The second retains the prime information in $A_r(n)$,
with a factor uniformly close to one. The reciprocal-sum
conditions specify when no loss in this coefficient occurs.
Theorem~\ref{thm:B} refines \eqref{eq:global} by using the largest
prime divisor of $n$.

For fixed rank, we also compare the two constants asymptotically.
Let $w_r(m)$ be the maximum cardinality of an $m$-hollow subset
of $C_m^r$, and put
\[
                 W_r=\limsup_{\substack{p\to\infty\\p\ {\rm prime}}}w_r(p).
\]
\begin{theorem}\label{thm:lim}
For every positive integer $r$, we have
\[
 \limsup_{n\to\infty}\frac{\T(C_n^r)}n
 =\limsup_{\substack{n\to\infty\\n\ {\rm odd}}}\frac{\T(C_n^r)}n
 =\limsup_{n\to\infty}\frac{\s(C_n^r)}n=W_r.
\]
\end{theorem}

The equality of the upper limits for $\T$ and $\s$ follows by
showing that almost all terms in a sequence close to the relevant
asymptotic length have order $n$. The identification of the common
value with $W_r$ uses \cite[Theorem 1.2]{HZ1}. We use the first
version \cite{HZ1} for this general result and the second version
\cite{HZ2} for the rank-three argument.

Our proofs use labelled sequences to preserve cross-number
information under quotient operations. To a term $x\in C_n^r$
we initially assign $d=n/\ord(x)$, so the cross number of a
subsequence is its total weight divided by $n$. When a block is
replaced by its sum in a quotient, its new order may be smaller
than expected. Retaining an admissible divisor as a separate
label preserves the required integer weight. Compression for
the different prime divisors then bounds the number of terms
with labels greater than one. Group-algebra methods, which have
a long history in zero-sum theory \cite{Olson}, supply the prime
bounds. Here bases in quotients of the group algebra by powers of its
augmentation ideal and
a generating-polynomial factorization give the required estimates.

The inverse arguments share a final completion step. Once $c$
elements of weight one each occur at least $2(n-1)/3$ times,
covering in every divisor quotient allows each exceptional
position to be assigned to a missing core multiplicity. The
resulting deficit inequality yields both equality and stability.
In rank two, a suitable divisor and Property D provide the
required large multiplicities. In rank three, we use the
concentration and geometric arguments of Han and Zhang
\cite{HZ2}, and establish covering at every divisor, including
the small divisors.

Sections~\ref{sec:pre} and~\ref{sec:completion} contain the
compression and completion lemmas. We prove
Theorem~\ref{thm:main}\textup{(i)} in Section~\ref{sec:plane},
Theorems~\ref{thm:uniform} and~\ref{thm:lim} in
Sections~\ref{sec:uniform} and~\ref{sec:lim}, respectively, and
Theorem~\ref{thm:main}\textup{(ii)} in Section~\ref{sec:three}.
The appendix gives a bound for rank two which is also valid for
even exponents.

\section{Notation and preliminaries}\label{sec:pre}

Let $\mathbb N$ be the set of positive integers. For real numbers $a,b$, let $[a,b]=\{x\in\Z:a\le x\le b\}$. Let $G$ be a finite abelian group and let $\F(G)$ denote the free abelian monoid with basis $G$. We write a sequence $S\in\F(G)$ in the form
\[
 S=g_1\cdot\ldots\cdot g_\ell=\prod_{g\in G}g^{\vv_g(S)}.
\]
We use $\supp(S)$ for its support, $|S|=\ell$ for its length and $\sigma(S)=\sum_{i=1}^\ell g_i$ for its sum. By $U\mid S$ we mean that $U$ is a subsequence of $S$. Disjoint subsequences use disjoint sets of indices. For $j\in[0,\ell]$ let $\Sigma_j(S)=\{\sigma(U): U\mid S,\ |U|=j\}$. For $B\subset G$ and $j\in\mathbb N$, let $jB$ denote the set of sums of $j$ elements of $B$, with repetitions allowed. For a group $G$ we use $dG=\{dg:g\in G\}$.

Throughout, $\G=C_n^r=(\Z/n\Z)^r$. For $d\mid n$ we use the maps
\[
 \pi_d:\G\longrightarrow G_{d,r},\qquad
 \iota_d:G_{n/d,r}\longrightarrow d\G,
\]
where $\pi_d$ is reduction modulo $d$ and $\iota_d$ is the isomorphism induced by multiplication by $d$. For $y\in d\G$, we also write $y/d$ for $\iota_d^{-1}(y)$. In particular, $(dx)/d=\pi_{n/d}(x)$ for $x\in\G$. No relative primality assumption on $d$ and $n/d$ is needed.

Put $s_r(n)=\s(\G)-1$. We shall use the well-known inequality
\begin{equation}\label{eq:ordinary}
          s_r(ab)\le s_r(a)+a s_r(b) \qquad (a,b\in\mathbb N).
\end{equation}
Indeed, from a sequence over $G_{ab,r}$ having no zero-sum subsequence of length $ab$, successively remove subsequences of length $a$ whose sums belong to $aG_{ab,r}$ until this is no longer possible. At most $s_r(a)$ terms remain. The sums of the removed subsequences, divided by $a$, form a sequence over $G_{b,r}$ having no zero-sum subsequence of length $b$. This proves \eqref{eq:ordinary}. In particular,
\begin{equation}\label{eq:Aprime}
          s_r(d)\le A_r(n)(d-1)\qquad\text{for every } d\mid n,\quad n\ge 2.
\end{equation}

Indeed, set $C=A_r(n)$. Starting from $s_r(1)=0$, adjoining a
prime factor $p\mid n$ gives the induction step
\[
 s_r(ap)\le s_r(a)+a s_r(p)
          \le C(a-1)+aC(p-1)=C(ap-1).
\]

\begin{definition}\label{def:label}
A labelled sequence over $\G$ is a sequence of pairs $(x,d)$ with $d\mid n$ and $x\in d\G$. For a labelled subsequence $U=\prod_{i=1}^k(x_i,d_i)$,
its sum and its weight are, respectively,
\[
          \sigma(U)=\sum_{i=1}^k x_i\in\G,
          \qquad \wt(U)=\sum_{i=1}^k d_i\in\Z.
\]
 Let $F_r(n)$ be the maximum length of a labelled sequence over $\G$ having no zero-sum subsequence of weight $n$.
\end{definition}

The use of divisors as labels extends the formulation of Gao and Mu \cite[Proposition 2.5(i)]{GM} for cyclic groups of odd order. For $x\in\G$ put $d=n/\ord(x)$. Then $x\in d\G$, since the kernel of multiplication by $n/d$ is $d\G$. With this choice the weight of any subsequence $U$ is $n\kk(U)$. On giving every term weight one instead, we recover the ordinary prescribed length problem. Thus
\begin{equation}\label{eq:sandwich}
          \max\{\T(\G)-1,s_r(n)\}\le F_r(n).
\end{equation}
We have $s_r(1)=F_r(1)=0$.

Let $S$ be a labelled sequence over $\G$ with no zero-sum subsequence of weight $n$. For $d\mid n$ let $S_d$ be the sequence of first coordinates of its terms of weight $d$. Put
\[
 x_d=|S_d|,\qquad L=|S|,\qquad M=L-x_1,\qquad
 X_p=\sum_{\substack{d\mid n\\p\mid d}}x_d\quad(p\mid n,\ p\text{ prime}).
\]
Dividing the terms of $S_d$ by $d$, we obtain a sequence over $G_{n/d,r}$ with no zero-sum subsequence of length $n/d$. Consequently
\begin{equation}\label{eq:layer}
                       x_d\le s_r(n/d).
\end{equation}
This also proves the finiteness of $F_r(n)$ and gives $x_n=0$.

\begin{lemma}\label{lem:compression}
Let $n,r\in\mathbb N$, and let $S$ be a labelled sequence over $\G$ with no zero-sum subsequence of weight $n$. Let $Q\mid n$. For every $d\mid n$ put $g_d=\gcd(d,Q)$ and $u_d=Q/g_d$. There exist integers $R_d$ such that
\begin{equation}\label{eq:compression}
  0\le R_d\le\min\{x_d,s_r(u_d)\},\qquad
  \sum_{d\mid n}g_d(x_d-R_d)\le QF_r(n/Q).
\end{equation}
In particular, for each prime divisor $p$ of $n$,
\begin{align}
 x_1+pX_p&\le pF_r(n/p)+s_r(p),\label{eq:one}\\
 L+(p-1)X_p&\le pF_r(n/p)+s_r(p)
     +\sum_{\substack{d\mid n,\ d>1\\p\nmid d}}\min\{x_d,s_r(p)\}.\label{eq:all}
\end{align}
\end{lemma}
\begin{proof}
Fix $d\mid n$ and write $g=g_d$, $u=u_d$ and $d'=d/g$.
Then
\[
        du=Qd'=\lcm(d,Q)\mid n,
        \qquad d\G/(du)\G\cong C_u^r.
\]
Successively remove from the weight-$d$ layer disjoint subsequences $U$ of length
$u$ with $\sigma(U)\in(du)\G$. Once this is no longer possible,
the remainder has length $R_d\le s_r(u)$.
For each removed $U$, put $z=\sigma(U)/Q$. Since
$(du)\G=Qd'\G$, we have
\[
 z\in d'G_{n/Q,r},\qquad d'\mid n/Q,
 \qquad \sigma(U)=\iota_Q(z),\qquad \wt(U)=ud=Qd'.
\]
Replace $U$ by $(z,d')$. Thus both its sum and its weight are
preserved after multiplication by $Q$.

Perform this operation in every layer, and denote the resulting
labelled sequence over $G_{n/Q,r}$ by $S'$. A zero-sum subsequence
of weight $n/Q$ in $S'$ would select disjoint original blocks of
total weight $n$ and sum $\iota_Q(0)=0$. Hence
\[
 \sum_{d\mid n}g_d(x_d-R_d)
     =Q\sum_{d\mid n}\frac{x_d-R_d}{u_d}
     =Q|S'|\le QF_r(n/Q),
\]
which proves \eqref{eq:compression}.

If $Q=p$ is prime, then $u_d=1$ and $R_d=0$ whenever $p\mid d$.
The same inequality becomes
\[
 (x_1-R_1)+pX_p
       +\sum_{\substack{d>1\\p\nmid d}}(x_d-R_d)
                \le pF_r(n/p).
\]
Dropping the final nonnegative sum and using $R_1\le s_r(p)$
gives \eqref{eq:one}. Alternatively, the left-hand side equals
\[
 L+(p-1)X_p-R_1
       -\sum_{\substack{d>1\\p\nmid d}}R_d.
\]
Now $R_d\le\min\{x_d,s_r(p)\}$ for $p\nmid d$ gives
\eqref{eq:all}.
\end{proof}

For $n\in\mathbb N$, let $\tau(n)$ be the number of its positive divisors, $\omega(n)$ the number of distinct prime divisors, and $\Omega(n)=\sum_{p\mid n}v_p(n)$, where $v_p(n)$ is the exponent of $p$ in $n$. In sums over $d$ below it is understood that $d\mid n$.

\begin{lemma}\label{lem:counts}
Let $n\ge2$, $r\ge1$, and let $S$ be a labelled sequence over $\G$
with no zero-sum subsequence of weight $n$. Suppose that $C\ge A_r(n)$,
$L\ge C(n-1)$ and
\[
                 F_r(n/p)\le C(n/p-1)
                 \quad\text{for every prime }p\mid n.
\]
Put $\eps=L-C(n-1)$. For each prime $p\mid n$, set
$A_p=s_r(p)/(p-1)$ and $\Delta_p=C-A_p$. Then
\begin{align}
 pX_p&\le M-(p-1)\Delta_p-\eps,\label{eq:px}\\
 X_p+\Delta_p+\frac{\eps}{p-1}
 &\le\sum_{\substack{d>1\\p\nmid d}}
       \min\{A_p,x_d/(p-1)\}
 \le A_p\left(\frac{\tau(n)}{v_p(n)+1}-1\right),\label{eq:xx}\\
 M&\ge \Delta_p(p-1)n/p+\eps,\label{eq:lowerM}\\
 (1-H(n)+1/p)M
 &\le A_p\bigl(\Omega(n)-v_p(n)\bigr)
           -\Delta_p-\frac{\eps}{p-1}.\label{eq:tail}
\end{align}
In particular, $M>0$ implies $H(n)>1$.
\end{lemma}
\begin{proof}
For each prime $p\mid n$, the induction bound and
$s_r(p)=A_p(p-1)$ give
\[
 \begin{aligned}
 pF_r(n/p)+s_r(p)
   &\le C(n-p)+A_p(p-1)\\
   &=C(n-1)-(p-1)\Delta_p.
 \end{aligned}
\]
Since $x_1=C(n-1)+\eps-M$, inequality~\eqref{eq:one} yields
\[
 C(n-1)+\eps-M+pX_p
       \le C(n-1)-(p-1)\Delta_p,
\]
which is \eqref{eq:px}. Similarly, \eqref{eq:all} yields
\[
 \begin{aligned}
 (p-1)(X_p+\Delta_p)+\eps
   &\le\sum_{\substack{d>1\\p\nmid d}}\min\{x_d,s_r(p)\}\\
   &=(p-1)\sum_{\substack{d>1\\p\nmid d}}
                      \min\{x_d/(p-1),A_p\}.
 \end{aligned}
\]
Divide by $p-1$ and note that exactly
$\tau(n)/(v_p(n)+1)-1$ divisors $d>1$ are not divisible by $p$.
This proves both inequalities in \eqref{eq:xx}.

Apply \eqref{eq:ordinary} with $a=n/p$ and $b=p$. By
\eqref{eq:Aprime},
\[
 \begin{aligned}
 x_1\le s_r(n)
   &\le C(n/p-1)+(n/p)A_p(p-1)\\
   &=C(n-1)-(n/p)(p-1)\Delta_p.
 \end{aligned}
\]
Subtracting this from $L=C(n-1)+\eps$ proves \eqref{eq:lowerM}.

For the remaining bound, put $J=\sum_{d>1}(\omega(d)-1)x_d$.
Double-counting the prime divisors of each label gives
\[
            \sum_{q\mid n}X_q
               =\sum_{d>1}\omega(d)x_d=M+J.
\]
The prime-power divisors in \eqref{eq:xx} contribute at most
$A_p(\Omega(n)-v_p(n))$. The other divisors have $\omega(d)\ge2$,
so their contribution is at most
\[
 \frac1{p-1}\sum_{\substack{d>1\\\omega(d)\ge2}}x_d
          \le\frac{J}{p-1}.
\]
Using $X_q\le M/q$ from \eqref{eq:px} for $q\ne p$, we obtain
\[
 \begin{aligned}
 M+J
   &=X_p+\sum_{\substack{q\mid n\\q\ne p}}X_q\\
   &\le A_p(\Omega(n)-v_p(n))
        +\frac{J}{p-1}-\Delta_p-\frac{\eps}{p-1}
        +\left(H(n)-\frac1p\right)M.
 \end{aligned}
\]
Move the terms involving $M$ and $J$ to the left. This gives
\[
 \left(1-H(n)+\frac1p\right)M+\frac{p-2}{p-1}J
 \le A_p(\Omega(n)-v_p(n))-\Delta_p-\frac{\eps}{p-1}.
\]
Since $J\ge0$ and $p\ge2$, dropping its coefficient proves
\eqref{eq:tail}.

Finally, \eqref{eq:px} gives
$M\le\sum_{q\mid n}X_q\le H(n)M$.
If $H(n)=1$, multiplication by $N=\prod_{q\mid n}q$ gives
$\sum_{q\mid n}N/q=N$. Modulo any $p\mid n$, this implies
$N/p\equiv0\pmod p$, although $p\nmid N/p$. Thus $M>0$ forces
$H(n)>1$.
\end{proof}

\begin{proposition}\label{prop:smallH}
Let $n\ge2$ and $r\ge1$. If $H(n)\le1$, then $F_r(n)\le A_r(n)(n-1)$. Moreover, if equality holds, every labelled sequence attaining $F_r(n)$ has all its terms of weight one.
\end{proposition}
\begin{proof}
We use induction on $n$, starting with $F_r(1)=0$. If $L\ge A_r(n)(n-1)$, the induction hypothesis at the proper divisors permits us to apply Lemma~\ref{lem:counts} with $C=A_r(n)$. Thus $M=0$, whence $L=x_1\le s_r(n)\le C(n-1)$.
\end{proof}

\begin{corollary}\label{cor:powers}
Let $p$ be a prime and $a,r\in\mathbb N$. Then
\[
             \T(C_{p^a}^r)\le 1+\frac{p^a-1}{p-1}\big(\s(C_p^r)-1\big).
\]
If $n=3^a5^b>1$ with $a,b\ge0$, then $\T(C_n^3)=9n-8$.
\end{corollary}
\begin{proof}
Apply \eqref{eq:sandwich} and Proposition~\ref{prop:smallH}. For the second assertion use $H(n)\le 1/3+1/5$ and \cite[Lemma 4.4]{GHJLW}.
\end{proof}

\section{A completion lemma}\label{sec:completion}

We first record a consequence of hollowness. The injectivity assertion will also be used to describe the translates of extremal sequences.

\begin{lemma}\label{lem:reduction}
Let $n\ge2$, $r\ge1$, and let $B$ be an $n$-hollow subset of $\G$ of cardinality $c$. If $m\mid n$ and $m>1$, then $\pi_m$ is injective on $B$ and $\pi_m(B)$ is $m$-hollow. If, in addition, $s_r(m)\le c(m-1)$, then
\begin{equation}\label{eq:cover}
                       (m-1)\pi_m(B)=G_{m,r}.
\end{equation}
\end{lemma}
\begin{proof}
If $b_1,\ldots,b_m\in B$ and $\sum_{i=1}^m\pi_m(b_i)=0$, repeating the sequence $b_1\cdot\ldots\cdot b_m$ exactly $n/m$ times gives a zero-sum sequence of length $n$. Therefore $b_1=\cdots=b_m$. Taking $m-1$ copies of one element and one copy of another proves injectivity. For $y\in G_{m,r}$, append $-y$ to $\prod_{b\in B}\pi_m(b)^{m-1}$. A zero-sum subsequence of length $m$ exists and must contain the appended term. Its other terms sum to $y$.
\end{proof}

The following lemma extends the multiplicity argument of Han and Zhang
\cite[Lemma 2.5]{HZ2} to terms of different weights. Its proof assigns
each exceptional position to the multiplicity that prevents its completion.

\begin{lemma}\label{lem:deficit}
Let $n\ge3$, $r\ge1$, and let $S$ be a labelled sequence over $\G$
with no zero-sum subsequence of weight $n$. Suppose that
$B=\{b_1,\ldots,b_c\}$ consists of $c\ge1$ distinct elements and
\[
                 h_i=\vv_{b_i}(S_1)\ge 2(n-1)/3
                 \qquad(i\in[1,c]).
\]
Then $B$ is $n$-hollow. If \eqref{eq:cover} holds for every divisor
$m>1$ of $n$, and $e=|S|-\sum_i h_i$, then
\begin{equation}\label{eq:deficit-weighted}
             |S|+e+\sum_{\substack{d\mid n\\d>1}}(d-2)x_d
                         \le c(n-1).
\end{equation}
In particular,
\begin{equation}\label{eq:deficit}
                         |S|+e\le c(n-1).
\end{equation}
Under this covering hypothesis, if $|S|=c(n-1)$, then $S=\prod_{i=1}^c(b_i,1)^{n-1}$.
\end{lemma}
\begin{proof}
Put $\delta_i=n-1-h_i$. Since $n$ copies of $(b_i,1)$ are forbidden,
the multiplicity hypothesis gives
\[
        0\le\delta_i\le(n-1)/3,
        \qquad h_j\ge2\delta_i\quad\text{for all }i,j.
\]
For a labelled sequence $U$, write
\[
                 \sigma_i(U)=\sigma(U)-\wt(U)b_i.
\]
This is additive under concatenation, vanishes on $(b_i,1)$, and
agrees with $\sigma(U)$ when $\wt(U)=n$. Consequently, a subsequence
$V\mid S$ using no $(b_i,1)$ cannot satisfy
\begin{equation}\label{eq:local-completion}
          \sigma_i(V)=0,\qquad \delta_i<\wt(V)\le n.
\end{equation}
Indeed, adjoining $n-\wt(V)\le n-1-\delta_i=h_i$ copies of $(b_i,1)$
would give a forbidden zero sum of weight $n$.

Suppose first that a nonconstant zero sum of length $n$ over $B$
exists. It must use some $b_i$ more than $h_i$ times. Deleting those
copies leaves a formal $\sigma_i$-zero sum $W$ of length
$u\in[1,\delta_i]$, using only the other elements of $B$.
Let $v=ku$ be the least multiple of $u$ exceeding $\delta_i$.
Then
\[
                  \delta_i<v\le2\delta_i<n.
\]
The sequence $W^k$ is available in $S_1$, since it uses at most
$v\le2\delta_i\le h_j$ copies of each $b_j$, $j\ne i$.
It satisfies \eqref{eq:local-completion}, a contradiction.
Thus $B$ is $n$-hollow.

Now assume the covering hypothesis, and let $R$ consist of the
positions outside the pairs $(b_i,1)$. For $(y,d)\mid R$, put
$m=n/d>1$; here $x_n=0$. Covering modulo $m$ and multiplying the
representation by $d$ give integers $a_j\ge0$ such that
\[
                  \sum_j a_j=n-d,
                  \qquad y+\sum_j a_jb_j=0.
\]
Choose any $i$ with $a_i>h_i$, which exists because otherwise this
relation is available in $S$. Assign $(y,d)$ to $i$. Deleting the
$a_i$ copies of $(b_i,1)$ leaves a formal $\sigma_i$-zero sum
consisting of this position and $a_j$ core copies for $j\ne i$,
of weight
\[
                  u=n-a_i=d+\sum_{j\ne i}a_j\le\delta_i.
\]
Since $u\ge d$ and $u=1$ would imply $(y,d)=(b_i,1)$, we have
\begin{equation}\label{eq:assigned-weight}
                          \max\{2,d\}\le u\le\delta_i.
\end{equation}

For each $i$, its assigned integers have total at most $\delta_i$.
Otherwise select distinct assigned positions until their total $v$
first exceeds $\delta_i$. At least two positions are selected, and
$\delta_i<v\le2\delta_i$. For each $j\ne i$, the required core
multiplicity is at most
\[
 \sum_\ell a_{j,\ell}
     \le v-\sum_\ell d_\ell
     \le2\delta_i-2\le h_j.
\]
These core copies are disjoint from the selected positions of $R$.
Their union has weight $v$ and $\sigma_i$-sum zero, contradicting
\eqref{eq:local-completion}.

Summing \eqref{eq:assigned-weight} over the positions of $R$ gives
\[
 2e+\sum_{d>1}(d-2)x_d
       \le\sum_i\delta_i=c(n-1)-|S|+e,
\]
which proves \eqref{eq:deficit-weighted} and \eqref{eq:deficit}.
If $|S|=c(n-1)$, then $e=0$ and the $c$ multiplicities, each at
most $n-1$, all equal $n-1$.
\end{proof}

\begin{proposition}\label{prop:translate}
Let $n\ge3$, $r\ge1$, and let $B$ be a nonempty $n$-hollow subset of $\G$ of cardinality $c$. The number of distinct translates of $B$ consisting entirely of elements of order $n$ is
\[
                          n^r\prod_{p\mid n}(1-c/p^r).
\]
\end{proposition}
\begin{proof}
Every element of $g+B$ has order $n$ if and only if $\pi_p(g)\notin-\pi_p(B)$ for every prime divisor $p$ of $n$. By Lemma~\ref{lem:reduction}, precisely $c$ residue classes are excluded modulo each $p$. The Chinese remainder theorem gives the stated number of choices for $g$. If $B+h=B$ with $h\ne0$, then for any $b\in B$ the sequence $(b-h)\cdot(b+h)\cdot b^{n-2}$ is a nonconstant zero-sum sequence of length $n$ for $n\ge3$, a contradiction. Hence different choices of $g$ give distinct translates. 
\end{proof}

\section{The case of rank two}\label{sec:plane}

We use two results on the ordinary zero-sum problem in $C_m^2$.
Reiher's theorem gives $s_2(m)=4(m-1)$ for every $m\ge2$
\cite{Reiher}. By Liu \cite[Corollary 1.4]{Liu}, every sequence of
length $4(m-1)$ without a zero-sum subsequence of length $m$ consists
of four distinct elements, each occurring $m-1$ times. We refer to the
latter assertion as Property D.

The proof has two parts. The counting inequalities provide a divisor
$m$ larger than the number of terms of weight greater than one, while
$n/m$ remains large. Property D then forces four elements of large
multiplicity, to which the completion lemma applies.

\begin{lemma}\label{lem:divisor}
Let $n\ge3$ be odd. Assume that $F_2(d)\le4(d-1)$ for every proper
divisor $d$ of $n$. Let $S$ be a labelled sequence over $C_n^2$ of
length $4(n-1)$ with no zero-sum subsequence of weight $n$. If $M>0$,
then there is a divisor $m$ of $n$ such that
\begin{equation}\label{eq:m}
                         M+1<m,\qquad 5m^3\le n.
\end{equation}
\end{lemma}
\begin{proof}
Write $n=\prod_{i=1}^k p_i^{a_i}$, where $p_1<\cdots<p_k$.
Let $q_i$ be the $i$th odd prime, and put
\[
 P_i=\prod_{j=1}^i p_j^{a_j},\quad
 N_i=\prod_{j=1}^i q_j,\quad P_0=N_0=1,\quad
 V=\prod_{i=1}^k p_i^{a_i-1}.
\]
Lemma~\ref{lem:counts}, with $C=4$, gives $H(n)>1$. Since $p_i\ge q_i$
and
\begin{equation}\label{eq:ranktwo-eight}
       \sum_{i=1}^8\frac1{q_i}
          =\frac{111429982}{111546435}<1,
\end{equation}
we have $k\ge9$.

Put $D=P_{k-2}$, and let $Y$ count the positions whose labels are
divisible by $p_{k-1}$ or $p_k$. For $j\ge8$, the $j+2$ odd integers
from $3$ to $2j+5$ include the three composites $9,15,21$, so
$q_j\ge2j+7$. Therefore \eqref{eq:px} gives
\[
 Y\le X_{p_{k-1}}+X_{p_k}
 \le M\left(\frac1{p_{k-1}}+\frac1{p_k}\right)
 <\frac{2M}{2k+5}.
\]
For $i\le k-2$, split the sum in \eqref{eq:xx} into labels dividing
$D$ and the remaining labels. The former contribute at most
$4(\tau(D)/(a_i+1)-1)$; the latter contribute at most $Y/(p_i-1)$.
Hence
\[
 X_{p_i}\le2\tau(D)-4+\frac{Y}{p_i-1}.
\]
Using the bounds $p_1\ge3$, $p_2\ge5$, $p_3\ge7$, $p_5\ge13$,
and $p_i\ge11$ for all remaining $i\ge4$, we have
\[
 1+\sum_{i=1}^{k-2}\frac1{p_i-1}
 \le1+\left(\frac12+\frac14+\frac16+\frac1{12}\right)
             +\frac{k-6}{10}
 =\frac{k+14}{10}.
\]
Every position of weight greater than one is counted by $Y$ or by
some $X_{p_i}$ with $i\le k-2$. Since $k\ge9$, it follows that
\[
 \begin{aligned}
 M&\le Y+\sum_{i=1}^{k-2}X_{p_i}\\
  &<2(k-2)(\tau(D)-2)
       +\frac{k+14}{5(2k+5)}M
   \le2(k-2)(\tau(D)-2)+\frac M5.
 \end{aligned}
\]
Thus $M<\frac52(k-2)(\tau(D)-2)$, and consequently
\begin{equation}\label{eq:ranktwo-sparse}
                 M+1\le\frac52(k-2)\tau(D)<D.
\end{equation}
To verify the last inequality, use $a+1\le2^a\le2p^{a-1}$:
\[
 \frac D{\tau(D)}
 \ge\prod_{i=1}^{k-2}\frac{p_i}{2}
 \ge\frac53\left(\frac32\right)^{k-2}
 >\frac52(k-2).
\]
At $k=9$ the last comparison is $3645/128>35/2$; it persists
because $3/2>(k-1)/(k-2)$.

Let $m$ be the least divisor of $D$ exceeding $M+1$, and put
$R=\max_{i\le k-2}p_i/P_{i-1}$. The real intervals $[d,Rd]$,
$d\mid P_i$, cover $[1,RP_i]$. Indeed, induction reduces this to
the overlap of $[p_i^j,RP_{i-1}p_i^j]$, $0\le j\le a_i$, which
follows from $p_i\le RP_{i-1}$. Consecutive divisors of $D$
therefore have ratio at most $R$, and $m\le R(M+1)$.

Choose $i\le k-2$ with $R=p_i/P_{i-1}$, and put
$I=[1,k]\setminus\{i,i+1,i+2\}$. Then
\[
 \begin{aligned}
 \frac n{R^3}
 &=VP_{i-1}^3\frac{p_ip_{i+1}p_{i+2}}{p_i^3}
                      \prod_{j\in I}p_j\\
 &\ge VN_{i-1}^3\prod_{j\in I}q_j
  =VN_k\frac{N_{i-1}^3}{q_iq_{i+1}q_{i+2}}.
 \end{aligned}
\]
Put $f_i=N_{i-1}^3/(q_iq_{i+1}q_{i+2})$. Bertrand's postulate gives
\[
 f_1=\frac1{105},\qquad
 \frac{f_{i+1}}{f_i}=\frac{q_i^4}{q_{i+3}}>\frac{q_i^3}{8}>1.
\]
Hence
\begin{equation}\label{eq:gap}
                         \frac n{R^3}\ge\frac{VN_k}{105}.
\end{equation}
It suffices to prove $525(M+1)^3\le VN_k$, because then
\[
       5m^3\le5R^3(M+1)^3\le R^3VN_k/105\le n.
\]

Suppose first that $9\le k\le14$. Put
$\eta_j=\sum_{i=2}^j1/q_i$ and $A_j=4j/(1-\eta_j)$.
By \eqref{eq:ranktwo-eight},
\[
 \eta_9<\frac23+\frac1{29}=\frac{61}{87}<\frac45,\qquad
 \eta_{14}<\frac23+\frac6{29}=\frac{76}{87}<\frac78.
\]
Let $h=\sum_{i=2}^k1/p_i\le\eta_k$ and $t=\Omega(n)-k$.
Since $V\ge3^t$ and $k\ge9$, Bernoulli's inequality gives
\[
 \Omega(n)=k+t\le k(1+1/k)^t
          \le k(10/9)^t\le kV^{1/3}.
\]
Applying \eqref{eq:tail} with $p=p_1$ now yields
\[
 M+1\le\frac{4(\Omega(n)-a_1)+1-h}{1-h}
       \le\frac{4\Omega(n)}{1-h}\le A_kV^{1/3}.
\]
We have $A_9<180$ and
\[
              525\cdot180^3=3061800000<3234846615=N_9.
\]
For $9\le j\le13$,
\[
 \frac{A_{j+1}}{A_j}
 =\frac{j+1}{j}
     \left(1+\frac1{q_{j+1}(1-\eta_{j+1})}\right)
 <\frac{10}{9}\left(1+\frac8{31}\right)
 =\frac{130}{93}<\frac32.
\]
Thus $A_{j+1}^3/A_j^3<27/8<q_{j+1}=N_{j+1}/N_j$.
Induction proves $525A_k^3<N_k$ throughout this range.

Now suppose that $k\ge15$. For an odd prime $p$, define
$f_p(a)=((a+1)/2)^3/p^{a-1}$ for $a\ge1$. Since
\[
 \begin{gathered}
 f_p(1)=1,\qquad f_p(2)=\frac{27}{8p},\\
 \frac{f_p(a+1)}{f_p(a)}
   =\frac1p\left(\frac{a+2}{a+1}\right)^3
   \le\frac{64}{81}<1\quad(a\ge2),
 \end{gathered}
\]
we have $f_p(a)\le1$ for $p\ge5$ and $f_3(a)\le9/8$.
Consequently
\[
 \tau(D)^3
 =8^{k-2}\prod_{i=1}^{k-2}p_i^{a_i-1}f_{p_i}(a_i)
 \le8^{k-2}(9/8)V.
\]
Together with \eqref{eq:ranktwo-sparse}, this gives
$525(M+1)^3\le VB_k$, where
\[
              B_k=525\left(\frac52(k-2)2^{k-2}\right)^3\frac98.
\]
For the initial comparison, pair the next six odd primes:
\[
 \begin{aligned}
 \frac{N_{15}}{N_9}
 &=(31\cdot53)(37\cdot47)(41\cdot43)\\
 &=1643\cdot1739\cdot1763>1600^3.
 \end{aligned}
\]
Using the bound $N_9>525\cdot180^3$ above, we obtain
\[
 \frac{B_{15}}{N_{15}}
 <\frac98\left(\frac{266240}{180\cdot1600}\right)^3
 <\frac98\left(\frac{15}{16}\right)^3
 =\frac{30375}{32768}<1.
\]
Here $\frac52(15-2)2^{13}=266240<270000
=(15/16)(180\cdot1600)$. Finally, for $k\ge15$,
\[
 \frac{B_{k+1}}{B_k}
 =8\left(\frac{k-1}{k-2}\right)^3
 \le\frac{21952}{2197}<10<q_{k+1}
 =\frac{N_{k+1}}{N_k}.
\]
Thus $B_k<N_k$ for every $k\ge15$, completing the proof.
\end{proof}

\begin{proposition}\label{prop:ranktwo}
Let $n\ge3$ be odd. Then $F_2(n)=4(n-1)$. Every labelled sequence
over $C_n^2$ of length $4(n-1)$ with no zero-sum subsequence of
weight $n$ has all its terms of weight one.
\end{proposition}
\begin{proof}
We induct on odd $n$, starting with $F_2(1)=0$. Let $S$ have length
$4(n-1)$ and no zero-sum subsequence of weight $n$. Suppose that
$M>0$, choose $m$ as in Lemma~\ref{lem:divisor}, and put
$a=n/m$ and $\ell=4(a-1)$. Thus $M\le m-2$ and $a\ge5m^2$.

A \emph{block} is a subsequence $U\mid S_1$ with $|U|=m$ and
$\sigma(U)\in mG_{n,2}$; its \emph{value} is
$\sigma(U)/m\in C_a^2$. Values of disjoint blocks have no zero-sum
subsequence of length $a$. Hence there are at most $\ell$ disjoint
blocks. Call a family of $\ell$ disjoint blocks \emph{complete}.

\claim{1} \emph{Every family of disjoint blocks extends to a complete
family, even if one prescribed unused position is excluded. All
complete families have the same sequence of values
$\prod_{z\in A}z^{a-1}$, where $A\subset C_a^2$ is an $a$-hollow
set of cardinality four.}

As long as fewer than $\ell$ blocks have been chosen, at least
\[
 |S_1|-(\ell-1)m=5m-4-M\ge4m-2
\]
terms remain. After excluding one position, Reiher's theorem modulo
$m$ still provides a block. Property D describes the values of any
complete family as asserted, with an initially unspecified support.
Fix one complete family, with support $A$. A block $U$ meets at most
$m$ members of this family, and it meets at least one, since otherwise
there would be $\ell+1$ disjoint blocks. Replace the intersecting
members by $U$ and extend again. Each old value still occurs at least
$a-1-m>0$ times. The new complete family has four distinct values by
Property D, so its support is exactly $A$ and the value of $U$ lies
in $A$.
Thus every block has value in $A$, and every complete family has the
stated value sequence. This also proves that $A$ is $a$-hollow.

\claim{2} \emph{Every residue class modulo $m$ containing at least
$m+1$ terms of $S_1$ consists of copies of one element of $C_n^2$.}

Take positions with terms $x,y$ in such a class. Choose a block $U$
containing $x$ and $m-1$ further terms of the class, avoiding $y$,
and extend it to a complete family avoiding $y$. Replacing $x$ by
$y$ gives another complete family. If $U'$ is the changed block,
Claim~1 gives $\sigma(U)/m=\sigma(U')/m$. The map
$mG_{n,2}\to C_a^2$ is an isomorphism, so
\[
                  x-y=\sigma(U)-\sigma(U')=0.
\]

\claim{3} \emph{Exactly four residue classes modulo $m$ contain at
least $m+1$ terms of $S_1$. Their common terms $b_1,\ldots,b_4$
satisfy $\vv_{b_i}(S_1)\ge2(n-1)/3$.}

Call these residue classes \emph{large}, and let $T\mid S_1$
consist of their terms. There are $m^2$ residue classes modulo $m$,
and each nonlarge class contains at most $m$ terms. Hence
$|S_1|-|T|\le m^3$.
By Claim~2 a large class has a common term $x$, and the block
$x^m$ shows that $\pi_a(x)\in A$.
Moreover, if a block $U\mid T$ has value $z$, then
\[
       \sigma(\pi_a(U))+(a-m)z=mz+(a-m)z=az=0.
\]
The $a$-hollowness of $A$ implies that all terms of $\pi_a(U)$
are equal to $z$.

We have $\pi_a(\supp(T))=A$. Otherwise a maximal disjoint family
of blocks in $T$ has at most $3(a-1)$ members, by Claim~1, and
leaves at most $4m-4$ terms. It follows that
\[
 4(n-1)-M-m^3\le |T|\le3(a-1)m+4m-4=3n+m-4.
\]
This would give
\[
             n\le M+m^3+m\le m^3+2m-2<5m^3\le n,
\]
a contradiction.
Choose $b_1,\ldots,b_4$ from large classes with distinct images
modulo $a$. Their distinct images modulo $m$ form an $m$-hollow
set: a nonconstant zero sum of length $m$ would give a block in $T$
whose images modulo $a$ are not all equal.

Suppose that a fifth large class has common term $x$. By
Lemma~\ref{lem:reduction} and Reiher's theorem, $-\pi_m(x)$ is a
sum of $m-1$ terms from $\{\pi_m(b_1),\ldots,\pi_m(b_4)\}$.
The resulting block in $T$ is constant modulo $a$, so all its terms
other than $x$ equal one $b_i$. Thus
$\pi_m(x)=\pi_m(b_i)$, a contradiction.
Finally, no element occurs $n$ times, so
\[
 \vv_{b_i}(S_1)\ge |T|-3(n-1)
       \ge n-1-M-m^3.
\]
The hypotheses on $m$ give
\[
 \begin{aligned}
 (n-1)-3(M+m^3)
   &\ge5m^3-1-3(m-2+m^3)\\
   &=2m^3-3m+5>0.
 \end{aligned}
\]
Thus $M+m^3\le(n-1)/3$, and
$\vv_{b_i}(S_1)\ge2(n-1)/3$, proving Claim~3.

Lemma~\ref{lem:deficit} now makes $B=\{b_1,\ldots,b_4\}$
$n$-hollow. Lemma~\ref{lem:reduction} and Reiher's theorem give
the covering property at every divisor of $n$. The number $e$ of
positions outside the four weight-one classes is at least $M$.
Thus \eqref{eq:deficit} gives
$4(n-1)+M\le |S|+e\le4(n-1)$, a contradiction. Therefore $M=0$.

If a longer labelled sequence had no zero-sum subsequence of weight
$n$, the result just proved, applied to its subsequences of length
$4(n-1)$, would force every term to have weight one. Reiher's
theorem then gives a contradiction. The reverse inequality
$F_2(n)\ge4(n-1)$ follows from \eqref{eq:sandwich}.
\end{proof}

\begin{proof}[Proof of Theorem~\ref{thm:main}\textup{(i)}]
Give each term $x$ weight $n/\ord(x)$. Proposition~\ref{prop:ranktwo}
gives the upper bound and forces every term of an extremal sequence
to have order $n$. Property D gives the stated form. Conversely, for
such a sequence, cross number one is equivalent to length $n$, so
hollowness excludes the required zero sum. Finally, $\{1,2\}^2$ is
$n$-hollow and all its elements have order $n$ when $n$ is odd;
repeating each element $n-1$ times proves the lower bound.
\end{proof}

\begin{corollary}\label{cor:plane}
Let $n\ge3$ be odd, $G=C_n^2$ and $S\in\F(G)$ with
$|S|=4(n-1)$. Then $S$ has no zero-sum subsequence of cross number
one if and only if
\[
 S=g^{n-1}\cdot(g+e_1)^{n-1}\cdot(g+e_2)^{n-1}
          \cdot(g+e_2-xe_1)^{n-1},
\]
where $(e_1,e_2)$ is a basis of $G$, $x\in[1,n-1]$,
$\gcd(x,n)=1$, and
\[
 \pi_p(-g)\notin\pi_p(\{0,e_1,e_2,e_2-xe_1\})
                  \quad\text{for every prime }p\mid n.
\]
For each fixed basis and each fixed $x$, there are
$n^2\prod_{p\mid n}(1-4/p^2)$ distinct such sequences.
\end{corollary}
\begin{proof}
By Theorem~\ref{thm:main}\textup{(i)}, Schmid's ordinary inverse
theorem \cite[Theorem 3.1(2)]{Schmid} applies, with Property D
supplied by \cite{Liu}. In $C_n^2$ every generating pair is a basis,
so both forms in that theorem reduce to the displayed form.
Conversely, in an $n$-term zero sum over
$\{0,e_1,e_2,e_2-xe_1\}$, the number of terms with second
coordinate $1$ lies in $[0,n]$ and is divisible by $n$. Thus all
terms lie in $\{0,e_1\}$ or in $\{e_2,e_2-xe_1\}$. In either
pair, the first coordinate forces the number of copies of either
element to be $0$ or $n$, since $\gcd(x,n)=1$. Hence all terms are
equal. Translation preserves hollowness. The residue condition
ensures that every term has order $n$, and
Proposition~\ref{prop:translate} gives the count.
\end{proof}

\section{Uniform upper bounds}\label{sec:uniform}

Summing \eqref{eq:layer} over all $d\mid n$ gives $F_r(n)\le\sum_{d\mid n}s_r(d)$. Even with a linear bound for each $s_r(d)$ this estimate involves the sum of the divisors of $n$. To obtain a bound linear in $n$, we use \eqref{eq:one} and \eqref{eq:all} simultaneously for the different prime divisors of $n$.

We begin with a lower bound which will be used to separate the prime $2$ from the odd primes.

\begin{lemma}\label{lem:product}
Let $n\ge3$ be odd and let $r=3a+b\ge1$, where $a\ge0$ and $b\in\{0,1,2\}$. Then
\[
                 \T(C_n^r)\ge9^a2^b(n-1)+1,\qquad
                 s_r(n)\ge9^a2^b(n-1).
\]
\end{lemma}
\begin{proof}
By the construction of Elsholtz \cite{Elsholtz} and Edel et al. \cite{Edel}, in the translated form given in \cite[Lemma 4.4]{GHJLW}, there is a nine-element $n$-hollow set in $C_n^3$ whose elements have order $n$. Take the Cartesian product of $a$ copies of this set and $b$ copies of $\{1,2\}\subset C_n$. The resulting set is $n$-hollow by projection to each factor, and every point has order $n$. Take $n-1$ copies of each point.
\end{proof}

\begin{lemma}\label{lem:oddminimal}
Let $r\ge3$, $n\ge2$ and $C\ge A_r(n)$. Suppose that
\[
 F_r(n)>C(n-1)\quad\text{and}\quad F_r(d)\le C(d-1)
                 \quad\text{for every proper divisor }d\text{ of }n.
\]
Then $n$ is odd and $\omega(n)\ge9$.
\end{lemma}
\begin{proof}
Choose $S$ attaining $F_r(n)$, and put $k=\omega(n)$.
Since $x_1\le A_r(n)(n-1)<|S|$, we have $M>0$.
Lemma~\ref{lem:counts} gives $H(n)>1$ and
\begin{equation}\label{eq:tau}
 M\le\sum_{p\mid n}X_p
     \le A_r(n)k\bigl(\tau(n)/2-1\bigr).
\end{equation}
For odd $n$, the condition $H(n)>1$ implies $k\ge9$, since the
reciprocals of the first eight odd primes sum to less than one.

Suppose that $n$ is even. Then $k\ge3$.
Lemma~\ref{lem:product} gives $C\ge9\cdot2^{r-3}$, so, with
$\Delta=C-2^r$, we have
\[
                  \Delta\ge C/9,
                  \qquad 2^r\le8\Delta,
                  \qquad M>n\Delta/2.
\]
The last bound is \eqref{eq:lowerM}. If $k\ge5$, then
$n>9k\tau(n)$, contradicting
$Cn/18<M<Ck\tau(n)/2$. The numerical inequality holds at the
product $2310$ of the first five primes, where $2310/32>45$.
Increasing a prime or exponent increases $n/\tau(n)$; adjoining
the next prime $q$ multiplies $n/(k\tau(n))$ by
$qk/(2(k+1))>1$. Hence $k\in\{3,4\}$.

Put $h=H(n)-1/2$ and $b=\Omega(n)-v_2(n)$. Since $h<1$,
\eqref{eq:tail} gives
\begin{equation}\label{eq:evenprime}
           \frac{(1-h)n}{2}
             <\frac{(1-h)M}{\Delta}<8b-1.
\end{equation}
If $k=4$, then $h\le71/105$ and $n\ge210\cdot3^{b-3}$, so
\[
             \frac{(1-h)n}{2}
                 \ge34\cdot3^{b-3}>8b-1\qquad(b\ge3),
\]
a contradiction. Here the last inequality follows from
$3^{b-3}\ge1+2(b-3)$.
If $k=3$, the condition $H(n)>1$ forces
$n=2^a3^u5^v$ with $a,u,v\ge1$. Then $h=8/15$ and $b=u+v$.
If $v\ge2$, the same contradiction follows from
$n/2\ge75\cdot3^{b-3}$ and
$(1-h)n/2\ge35\cdot3^{b-3}>8b-1$.

It remains to consider $n=2^a3^u5$. Put $m=n/5$ and
$D=C(m-1)-F_r(m)\ge0$. In a sequence attaining $F_r(m)$, denote
the counts by $x'_1,M'$ and $X'_q$. The ordinary bound gives
\[
 x'_1\le s_r(m)
       \le C(m/2-1)+(m/2)(C-\Delta)
       =C(m-1)-m\Delta/2,
 \qquad M'\ge m\Delta/2-D.
\]
Compression at $2$ and $3$ gives
$2X'_2\le M'+D-\Delta$ and $3X'_3\le M'+D$. Therefore
\[
 M'\le X'_2+X'_3
       \le\frac{M'+D-\Delta}{2}+\frac{M'+D}{3},
 \qquad M'\le5D-3\Delta.
\]
Combining these bounds yields
\begin{equation}\label{eq:saving-D}
                         D\ge\frac{m+6}{12}\Delta.
\end{equation}

At $n$, retain this saving in the compression at $5$. Since
$|S|>C(n-1)$, we obtain
\[
 M\le X_2+X_3+X_5
    <\frac{M-\Delta}{2}+\frac M3+\frac M5-D,
 \qquad M>15\Delta+30D.
\]
By \eqref{eq:saving-D}, $M>(30+n/2)\Delta$. As $b=u+1\ge2$,
\[
 \frac M\Delta>30+\frac n2
       \ge30+15\cdot3^{b-2}
       \ge15(2b-1)>\frac{15}{7}(8b-1),
\]
where $3^{b-2}\ge1+2(b-2)$. This contradicts
\eqref{eq:evenprime}, since $1-h=7/15$.
Thus $n$ is odd, as required.
\end{proof}

\begin{proposition}\label{prop:actual}
Let $r\ge3$, $n\ge2$ and $A=A_r(n)$. Then
\[
                      F_r(n)\le(1+10^{-8})A(n-1).
\]
If $\sum_{p\mid n,\,p>2}1/p\le1$, then $F_r(n)\le A(n-1)$.
\end{proposition}
\begin{proof}
Fix $A$ at the original integer $n$. Take $C=A$ under the additional hypothesis and $C=(1+10^{-8})A$ otherwise. If the assertion fails, let $d$ be the least divisor of $n$ with $F_r(d)>C(d-1)$. By Lemma~\ref{lem:oddminimal}, $d$ is odd and $k=\omega(d)\ge9$. We have $H(d)>1$, which proves the assertion under the additional hypothesis.

Now $C=(1+10^{-8})A$. For a sequence attaining $F_r(d)$ we have $M>10^{-8}A(d-1)$ by \eqref{eq:Aprime}. Let $p$ be the least prime divisor of $d$ and put $h=H(d)-1/p$. With $q_i,N_i$ as in the proof of Lemma~\ref{lem:divisor}, if $k\in\{9,10\}$, then \eqref{eq:tail} gives
\[
 \frac M{A(d-1)}\le \frac{\Omega(d)-v_p(d)}{(1-h)(d-1)}
 \le \frac{k-1}{(1-\sum_{i=2}^k1/q_i)(N_k-1)}<10^{-8}.
\]
Indeed, increasing any exponent multiplies the numerator in the middle expression by at most $k/(k-1)$ and its denominator by at least $3$. The last inequality follows by substitution, using $\sum_{i=2}^9 1/q_i<0.701$ and $\sum_{i=2}^{10}1/q_i<0.733$. For $k\ge11$, \eqref{eq:tau} gives
\[
                 \frac{M}{A(d-1)}\le\frac{k\tau(d)}{2(d-1)}
                       \le\frac{k2^{k-1}}{N_k-1}<10^{-8}.
\]
The last inequality holds at $k=11$ and the quotient decreases thereafter. Both cases give a contradiction.
\end{proof}

For $r\ge3$ put $B_r(2)=2^r$. For an odd prime $p$, write
\[
        r-1=pt+\ell,\qquad 0\le\ell<p,\qquad k=r-1-t,
\]
and define
\begin{equation}\label{eq:B}
 B_r(p)=2\binom{r+k}{r}-\frac{\ell}{p-1}\binom{r+k-1}{r-1}.
\end{equation}
In the next lemma we refine the group algebra argument of Han and Zhang
\cite[Proposition 3.1]{HZ} by using different powers of the augmentation
ideal. The proof uses only bases in quotient spaces and a polynomial
factorization.

\begin{lemma}\label{lem:moment}
For every prime $p$ and every integer $r\ge3$, we have
$s_r(p)\le B_r(p)(p-1)$.
\end{lemma}
\begin{proof}
The case $p=2$ follows from the pigeonhole principle. Suppose that $p$
is odd, and retain $r-1=pt+\ell$ and $k=r-1-t$ from \eqref{eq:B}.
Put $b_j=\binom{r+j}{r}$ and
\[
 N=(2p-2-\ell)b_k+\ell b_{k-1}+1
   =B_r(p)(p-1)+1.
\]
Let $x_1,\ldots,x_N$ be a sequence over $C_p^r$.

In $R=\Fp[C_p^r]$, write $X^x$ for the basis element corresponding
to $x$, and let $I$ be the augmentation ideal. With
$Y_i=X^{e_i}-1$ for a basis $e_1,\ldots,e_r$ of $C_p^r$, we have
\[
 R\cong\Fp[Y_1,\ldots,Y_r]/(Y_1^p,\ldots,Y_r^p),
 \qquad I=(Y_1,\ldots,Y_r).
\]
The monomial basis gives
\begin{equation}\label{eq:moment-nilpotence}
 I^{r(p-1)+1}=0,
 \qquad \dim_{\Fp}(R/I^{j+1})\le b_j\quad(j\ge0).
\end{equation}

Choose $2p-2$ integers $k_j$, of which $\ell$ equal $k-1$ and the
others equal $k$. Successively choose disjoint index sets
$I_1,\ldots,I_{2p-2}$ as follows: at step $j$, the classes
$X^{x_i}+I^{k_j+1}$ with $i\in I_j$ form a basis of the span of
the classes of all remaining terms. Then $|I_j|\le b_{k_j}$.
Their total size is at most $N-1$, so an index $i_*$ remains.
Put $u=X^{x_{i_*}}$. By the basis property, there are linear
combinations
\begin{equation}\label{eq:moment-errors}
 f_j\in\operatorname{span}_{\Fp}\{X^{x_i}:i\in I_j\},
 \qquad \eta_j:=f_j-u\in I^{k_j+1}.
\end{equation}
Finally put $I_{2p-1}=\{i_*\}$, $f_{2p-1}=u$ and
$\eta_{2p-1}=0$.

Any product of $p$ distinct indexed errors is zero. Indeed, it either
contains $\eta_{2p-1}$ or belongs to $I^{p(k+1)-\ell}$, and
\[
 p(k+1)-\ell=pr-(pt+\ell)=pr-(r-1)=r(p-1)+1.
\]
Consider the polynomial
\[
 P(z)=\prod_{j=1}^{2p-1}(1+zf_j)
     =\prod_{j=1}^{2p-1}\bigl((1+zu)+z\eta_j\bigr)\in R[z].
\]
In the expansion on the right, every surviving term contains at most
$p-1$ error factors and hence at least $p$ factors $1+zu$. Therefore
\begin{equation}\label{eq:moment-factorization}
 P(z)=(1+zu)^pQ(z)=(1+z^pu^p)Q(z),
 \qquad \deg Q\le p-1,\quad Q(0)=1.
\end{equation}
It follows that $[z^p]P(z)=u^p=X^{px_{i_*}}=1$.

Each group-basis term contributing to $[z^p]P(z)$ selects one
original position from each of $p$ distinct sets $I_j$. These
positions are distinct. The coefficient of $X^0$ in $[z^p]P(z)$
is one, so at least one selection has sum zero. This proves the lemma.
\end{proof}

\begin{remark}
The dimension in \eqref{eq:moment-nilpotence} is exactly
\[
 \dim_{\Fp}(R/I^{j+1})
   =\sum_{a=0}^j[z^a](1+z+\cdots+z^{p-1})^r.
\]
Thus these dimensions can replace $b_k$ and $b_{k-1}$ in the
expression for $N$. We use the simpler bound \eqref{eq:B} when
comparing different primes.
\end{remark}

\begin{lemma}\label{lem:compare}
Let $r\ge3$. Then $B_r(p)$ is nondecreasing on the primes. For odd
primes $p,q$ with $q\ge2p-1$, we have
\[
                      1-\frac{B_r(p)}{B_r(q)}\ge\frac1{8(p-1)}.
\]
\end{lemma}
\begin{proof}
Lemmas~\ref{lem:product} and~\ref{lem:moment} give
$B_r(3)\ge2^r=B_r(2)$. Let $3\le p<q$, and let $k_p,k_q$ be the
corresponding integers in \eqref{eq:B}. Put
\[
 b_j=\binom{r+j}{r},\qquad
 \delta_j=b_j-b_{j-1}=\binom{r+j-1}{r-1}.
\]
Since $k_p=r-1-\lfloor(r-1)/p\rfloor$, we have $k_p\le k_q$.

If $k_p=k<k_q$, then $0\le\ell/(q-1)\le1$ in the definition
of $B_r(q)$, and consequently
\[
 B_r(q)\ge b_{k_q}+b_{k_q-1}
          \ge b_{k+1}+b_k\ge3b_k,
 \qquad B_r(p)\le2b_k.
\]
Here $b_{k+1}-b_k=\delta_{k+1}$ and
$\delta_{k+1}/b_k=r/(k+1)\ge1$. This proves monotonicity and gives
$1-B_r(p)/B_r(q)\ge1/3\ge1/[8(p-1)]$ in this case.

Suppose now that $k_p=k_q=k$. Then $t=r-1-k$ is the same for both
primes, and $\ell=k-(p-1)t$ for the prime $p$. Substitution into
\eqref{eq:B} yields
\[
 B_r(q)-B_r(p)
       =k\delta_k\left(\frac1{p-1}-\frac1{q-1}\right)>0.
\]
If $q\ge2p-1$, then $q-1\ge2(p-1)$. Since
$B_r(q)\le2b_k$, $\delta_k/b_k=r/(r+k)\ge1/2$, and $k\ge1$,
we obtain
\begin{align*}
 1-\frac{B_r(p)}{B_r(q)}
 &\ge\frac{k\delta_k}{2b_k}
       \left(\frac1{p-1}-\frac1{q-1}\right)\\
 &\ge\frac{k}{4}\cdot\frac1{2(p-1)}
  \ge\frac1{8(p-1)}.
\end{align*}
This proves both assertions.
\end{proof}

\begin{theorem}\label{thm:B}
Let $r\ge3$, $n\ge2$, and let $P$ be the largest prime divisor of $n$.
Then
\[
                    F_r(n)\le\lfloor B_r(P)(n-1)\rfloor.
\]
\end{theorem}
\begin{proof}
Put $C=B_r(P)$. Lemmas~\ref{lem:moment} and~\ref{lem:compare} give
$C\ge A_r(n)$. Suppose that $d$ is the least divisor of $n$ with
$F_r(d)>C(d-1)$. By Lemma~\ref{lem:oddminimal}, $d$ is odd and
$k=\omega(d)\ge9$.

Let $p$ and $q$ be the smallest and largest prime divisors of $d$.
Since $1<H(d)\le k/p$, we have $p<k$. The $k$ distinct odd primes
are spaced at least two apart, so
\[
                  q\ge p+2(k-1)\ge2p-1.
\]
Since $P\ge q$, Lemma~\ref{lem:compare} yields
\[
 \frac{B_r(p)}C\le\frac{B_r(p)}{B_r(q)}
       \le1-\frac1{8(p-1)}.
\]
Consequently
\[
 \Delta_p=C-\frac{s_r(p)}{p-1}
       \ge C-B_r(p)\ge\frac{C}{8(p-1)}.
\]
For a sequence attaining $F_r(d)$, \eqref{eq:lowerM} and
\eqref{eq:tau} now give
\[
                 \frac{Cd}{8p}<M\le\frac{Ck\tau(d)}2,
                 \qquad\text{hence}\qquad
                 \frac{d}{p\tau(d)}<4k.
\]

Write $d=\prod_{i=1}^kp_i^{a_i}$, with $p_1=p<p_2<\cdots<p_k$,
and let $q_i$ be the $i$th odd prime and $N_k=\prod_{i=1}^kq_i$.
The factors $p^a/(a+1)$ increase with $a\ge1$, and $p_i\ge q_i$.
Therefore
\[
 \frac{d}{p\tau(d)}
 =\frac{p^{a_1-1}}{a_1+1}
       \prod_{i=2}^k\frac{p_i^{a_i}}{a_i+1}
 \ge\frac12\prod_{i=2}^k\frac{q_i}{2}
 =\frac{N_k}{3\cdot2^k}>4k.
\]
The last inequality holds at $k=9$, where $N_9=3234846615$;
the ratio of its left side to its right side increases by the factor
$q_{k+1}k/(2(k+1))>1$ at each subsequent step. This contradiction
proves $F_r(n)\le C(n-1)$. Taking the integer part gives the theorem.
\end{proof}

\begin{proof}[Proof of Theorem~\ref{thm:uniform}]
Every finite abelian group of exponent $n$ and rank at most $r$ embeds in $\G$. An embedding preserves orders and zero-sum subsequences. Thus \eqref{eq:sandwich}, Proposition~\ref{prop:smallH} and Proposition~\ref{prop:actual} give all assertions except \eqref{eq:global}. For $r\ge3$ apply Theorem~\ref{thm:B} and use $B_r(P)\le2\binom{2r-1}{r}=\binom{2r}{r}$. For $r=1$ use \cite{GM}.

For $r=2$, we prove $F_2(n)\le6(n-1)$. If $n$ is a least counterexample, take $S$ attaining $F_2(n)$. By Reiher's theorem $M>2(n-1)$. By Lemma~\ref{lem:counts}, $H(n)>1$, $k=\omega(n)\ge3$ and $M\le4k(\tau(n)/2-1)$. This contradicts $n-1\ge k\tau(n)$ for $k\ge3$, which follows by starting with $2\cdot3\cdot5$ and increasing prime factors or exponents, or adjoining larger primes.
\end{proof}

\section{The asymptotic constant}\label{sec:lim}

In this section $r$ is fixed. We first prove the transfer from $F_r$ to $s_r$. For a positive integer $b$ put
\[
               \lambda(b)=\limsup_{\substack{n\to\infty\\b\mid n}}F_r(n)/n.
\]
These numbers are finite by Theorem~\ref{thm:B} and the rank two estimate in the proof of Theorem~\ref{thm:uniform}, since $F_1(n)\le F_2(n)$.

\begin{lemma}\label{lem:concentration}
Fix $r,b\in\mathbb N$, and put $\kappa_n=2$ when $n$ is odd and
$\kappa_n=1$ when $n$ is even. There is a nonnegative function
$\rho_{r,b}(n)\to0$ as $n\to\infty$ through multiples of $b$
with the following property. If $b\mid n$ and $S$ is a labelled
sequence over $\G$ with no zero-sum subsequence of weight $n$, then
\begin{equation}\label{eq:quantitative-concentration}
 \sum_{\substack{d\mid n,\ d>1\\\gcd(d,b)=1}}x_d
     \le\frac{(\lambda(b)n-|S|)_+}{\kappa_n}
            +\rho_{r,b}(n)n,
 \qquad z_+=\max\{z,0\}.
\end{equation}
In particular, if $|S|/n\to\lambda(b)$, the sum on the left is
$o(n)$. For $b=1$ this gives $M=o(n)$.
\end{lemma}
\begin{proof}
Write $L=|S|$ and denote the sum in
\eqref{eq:quantitative-concentration} by $M_b$.
Choose $C_r$ such that $s_r(u)\le C_r(u-1)$ for all $u\ge1$, and put
\[
 \eps_b(X)=\sup_{\substack{u\in\mathbb N,\ u\ge X\\b\mid u}}
                 \left(\frac{F_r(u)}u-\lambda(b)\right)_+.
\]
The definition of $\lambda(b)$ gives $\eps_b(X)\to0$.
We shall compress at a single divisor containing all sufficiently
small prime divisors of $n$ outside $b$; the other labels contribute
only $o(n)$ by the layer bound.

\smallskip
\noindent\emph{Choosing the divisor.}
Let $\vartheta(y)=\sum_{p\le y}\log p$, with the sum over all primes.
Every prime in $(2^{j-1},2^j]$ divides
$\binom{2^j}{2^{j-1}}$, so
\[
 \vartheta(2^k)
    \le\sum_{j=1}^k\log\binom{2^j}{2^{j-1}}
    \le\sum_{j=1}^k2^j\log2<2^{k+1}\log2.
\]
Choosing $k$ with $2^{k-1}<y\le2^k$ gives
$\vartheta(y)<4y\log2<3y$ for $y\ge2$.
For sufficiently large $n$, set
\[
 y=\frac{\log n}{6},
 \qquad Q=\prod_{\substack{p\mid n,\ p\nmid b\\p\le y}}p.
\]
Then
\begin{equation}\label{eq:small-prime-divisor}
 Q\mid n,\qquad b\mid n/Q,\qquad
 \log Q\le\vartheta(y)<3y=\tfrac12\log n,
 \qquad Q\le\sqrt n.
\end{equation}

\smallskip
\noindent\emph{Labels with no prime divisor in $Q$.}
Let $m$ be the largest divisor of $n$ whose prime factors exceed $y$
and do not divide $b$, and put $k=\omega(m)$. The labels counted by
$M_b$ and relatively prime to $Q$ are exactly the divisors $d>1$
of $m$. Since $k\log y\le\log n$, we have
\[
 \sum_{p\mid m}\frac1p\le\frac{k}{y}
           \le\frac{\log n}{y\log y}=\frac6{\log y}.
\]
Using $-\log(1-1/p)\le1/(p-1)\le2/p$, we obtain
\[
 \prod_{p\mid m}(1-1/p)^{-1}
       \le\exp\!\left(2\sum_{p\mid m}\frac1p\right)
       \le\exp(12/\log y).
\]
The layer bound \eqref{eq:layer} consequently gives
\begin{equation}\label{eq:large-prime-labels}
 \begin{aligned}
 M_{\rm large}
   :=\sum_{\substack{d\mid m\\d>1}}x_d
   &\le C_rn\sum_{\substack{d\mid m\\d>1}}\frac1d\\
   &\le C_rn\left(\prod_{p\mid m}(1-1/p)^{-1}-1\right)\\
   &\le C_rn\bigl(\exp(12/\log y)-1\bigr)=o(n).
 \end{aligned}
\end{equation}
These estimates include $m=1$, with the empty product equal to one.

\smallskip
\noindent\emph{A single compression.}
Put $M_{\rm small}=M_b-M_{\rm large}$.
Whenever $\gcd(d,Q)>1$, we have
$\gcd(d,Q)-1\ge\kappa_n$. Lemma~\ref{lem:compression}, with
$g_d=\gcd(d,Q)$ and $u_d=Q/g_d$, therefore gives
\[
 \begin{aligned}
 L+\kappa_nM_{\rm small}
   &\le L+\sum_{d\mid n}(g_d-1)x_d
        =\sum_{d\mid n}g_dx_d\\
   &\le QF_r(n/Q)+\sum_{d\mid n}g_ds_r(u_d)\\
   &\le QF_r(n/Q)+C_r\sum_{d\mid n}(Q-g_d)\\
   &\le\lambda(b)n+n\eps_b(\sqrt n)+C_r\sqrt n\,\tau(n).
 \end{aligned}
\]
Here we used \eqref{eq:small-prime-divisor} and
$g_d(u_d-1)=Q-g_d$.
Replacing $\lambda(b)n-L$ by its positive part, dividing by
$\kappa_n$ and adding \eqref{eq:large-prime-labels} proves the lemma
with, for all sufficiently large $n$,
\[
 \rho_{r,b}(n)
    =\eps_b(\sqrt n)+\frac{C_r\tau(n)}{\sqrt n}
          +C_r\bigl(\exp(12/\log y)-1\bigr).
\]
This tends to zero. Indeed, $\tau(n)=n^{o(1)}$: for any $\eta>0$,
$a+1\le p^{a\eta}$ at all sufficiently large primes, and at each
remaining prime the ratio $(a+1)/p^{a\eta}$ is bounded independently
of $a$. Multiplication gives $\tau(n)\ll_\eta n^\eta$.
Increasing $\rho_{r,b}$ at the remaining finitely many integers
completes the statement for every $b\mid n$.
\end{proof}

\begin{proof}[Proof of Theorem~\ref{thm:lim}]
Choose a sequence of integers $n\to\infty$ along which $F_r(n)/n\to\lambda(1)$ and take a sequence attaining $F_r(n)$ for each $n$. Lemma~\ref{lem:concentration} yields
\[
              F_r(n)=x_1+o(n)\le s_r(n)+o(n).
\]
Together with \eqref{eq:sandwich}, this gives $\lambda(1)=\limsup_{n\to\infty}s_r(n)/n$.

Since $(p-1)w_r(p)\le s_r(p)$, the integers $w_r(p)$ are bounded. Thus $w_r(p)\le W_r$ for all sufficiently large primes $p$. By Han and Zhang \cite[Theorem 1.2]{HZ1}, we have $s_r(n)\le W_r n+o(n)$. Conversely, for infinitely many odd primes $p$,
\[
           \T(C_p^r)=\s(C_p^r)\ge W_r(p-1)+1
\]
by \cite[Theorem 1.1]{GHJLW} and the definition of $W_r$. This proves all the equalities.
\end{proof}

In particular, $W_1=2$, $W_2=4$ and $W_3=9$ by the cyclic result, Reiher's theorem and \cite[Lemma 2.4]{HZ1}, respectively. The general estimate in \cite[Theorem 1.2]{HZ1} gives $W_r\le\binom{2r-1}{r}+1$.

The same argument gives a smaller upper bound when the exponent is divisible by a fixed prime power and $s_r(p)/(p-1)<W_r$.

\begin{proposition}\label{prop:adic}
Let $r,a\in\mathbb N$ and let $p$ be a prime. Put $A=s_r(p)/(p-1)$. Then
\[
 \limsup_{\substack{n\to\infty\\p^a\mid n}}\frac{\T(C_n^r)}n
 \le\lambda(p^a)\le A+\frac{W_r-A}{p^a}\left(1+a\left(1-\frac1p\right)\right).
\]
In particular,
\[
                \limsup_{\substack{n\to\infty\\2\mid n}}
                     \frac{\T(C_n^3)}n\le\frac{35}{4}.
\]
\end{proposition}
\begin{proof}
Write $\lambda_j=\lambda(p^j)$. We have $\lambda_0=W_r$. Choose a sequence of multiples of $p^a$ with $F_r(n)/n\to\lambda_a$, and take labelled sequences attaining $F_r(n)$. By Lemma~\ref{lem:concentration}, $M=X_p+o(n)$. Hence \eqref{eq:one} gives
\[
                 pF_r(n)-(p-1)x_1\le \lambda_{a-1}n+o(n).
\]
On the other hand, \eqref{eq:ordinary} and \eqref{eq:Aprime} yield
\[
 x_1\le s_r(n/p^a)+(n/p^a)s_r(p^a)
          \le \left(A+\frac{W_r-A}{p^a}\right)n+o(n).
\]
Therefore
\[
 p^a(\lambda_a-A)\le p^{a-1}(\lambda_{a-1}-A)+(1-1/p)(W_r-A).
\]
Iteration proves the assertion. For the last inequality take $r=3$, $p=2$ and $a=1$.
\end{proof}

\begin{corollary}\label{cor:two}
Let $r\ge1$ and let $n\ge2$ be even. Then
\[
             \T(C_n^r)\ge (2^r-1)(n-1)+n/2.
\]
If $n$ is a power of two, then $\T(C_n^r)\le2^r(n-1)$. For fixed $r$ we have
\[
                  \lim_{v_2(n)\to\infty}\frac{F_r(n)}n=2^r.
\]
\end{corollary}
\begin{proof}
For the first assertion, take $n-1$ copies of each nonzero vector in $\{0,1\}^r$ and $n/2-1$ copies of $-e_1$, where $e_1$ is the first coordinate vector. All terms have order $n$. In any zero-sum subsequence of length $n$, each coordinate other than the first must be constant. If one of these coordinates is $1$, no copy of $-e_1$ occurs, so the first coordinate is constant as well, which is impossible. Otherwise only $e_1$ and $-e_1$ occur. The number of negative terms must be a multiple of $n/2$. A positive multiple exceeds the available $n/2-1$ copies, while zero would require $n$ copies of $e_1$, also impossible.

Let $n$ be a power of two. Give each term $x$ weight $n/\ord(x)$. Every term of weight one has nonzero image modulo $2$, so equal images can be paired leaving at most $2^r-1$ terms. All other weights are even. As in Lemma~\ref{lem:compression} with $Q=2$, the number of pairs plus the number of terms of even weight is at most $F_r(n/2)$ if the sequence has no zero-sum subsequence of cross number one. Thus
\[
       \T(C_n^r)\le2F_r(n/2)+2^r\le2^r(n-1)
\]
by Proposition~\ref{prop:smallH}, with $F_r(1)=0$.

Finally, $\{0,1\}^r$ is $n$-hollow, whence $F_r(n)\ge2^r(n-1)$. For the upper bound in the limit, apply Proposition~\ref{prop:adic} at $p=2$ for every fixed $a$ and then let $a$ tend to infinity.
\end{proof}

\section{The case of rank three}\label{sec:three}

The arguments of Han and Zhang \cite{HZ2} provide two ingredients: covering by nine-point hollow sets and concentration near nine elements. We need covering at every divisor of $n$ and concentration for sequences slightly shorter than $9(n-1)$. The following common preparation makes the passage to composite moduli explicit.

\begin{lemma}\label{lem:affine-model}
Let $r\ge1$ and let $E$ be a fixed finite nonempty set. For integers $n\to\infty$, choose $z_i\in C_n^r$ and subgroups $H_i\le C_n^r$ for $i\in E$, allowing these objects to depend on $n$. For $\varnothing\ne J\subset E$, put $H_J=\sum_{i\in J}H_i$ and
\[
 K_{J,n}=\left\{(u_i)\in C_n^J:
       \sum_{i\in J}u_i=0,\quad
       \sum_{i\in J}u_iz_i\in H_J\right\}.
\]
After passage to a subsequence there are fixed lattices $\Lambda_J\le\Z^J$ with the following properties.
\begin{enumerate}
\item The all-one row belongs to $\Lambda_J$, and restriction maps $\Lambda_J$ into $\Lambda_I$ whenever $\varnothing\ne I\subset J$.
\item We have $\operatorname{rank}\Lambda_J\le r+1$. For each chosen basis row $\lambda\in\Lambda_J$, there are, for all sufficiently large $n$, an element $b\in C_n$ and a homomorphism $f:C_n^r\to C_n$ such that
\begin{equation}\label{eq:affine}
 \lambda_i\equiv b+f(z_i)\pmod n\quad(i\in J),
 \qquad f(H_J)=0.
\end{equation}
\item If $x\in(0,1)^J$ and $\lambda\cdot x\in\Z$ for every $\lambda\in\Lambda_J$, then there are vectors of $K_{J,n}$ whose least nonnegative representatives $k_i$ satisfy $k_i/n\to x_i$.
\end{enumerate}
\end{lemma}
\begin{proof}
Apply \cite[Lemma 2.4]{HZ2} simultaneously to the finitely many kernels
$K_{J,n}$, and let $\Lambda_J$ be their eventual annihilator lattices.
This gives \textup{(iii)}. The length condition gives
$\mathbf1_J\in\Lambda_J$. Extending a vector of $K_{I,n}$ by zero
gives a vector of $K_{J,n}$, since $H_I\subset H_J$; hence
$\Lambda_J|_I\subset\Lambda_I$.

We use the following elementary matrix identity over $R=\Z/n\Z$:
\begin{equation}\label{eq:matrix-annihilator}
                  (\ker A)^\perp=\operatorname{row}_R(A),
\end{equation}
where orthogonality is with respect to the standard dot product.
Indeed, Smith normal form of an integer lift of $A$ reduces the
assertion to a diagonal entry $a$. If $g=\gcd(a,n)$, then
\[
 \ker(a:R\to R)=(n/g)R,
 \qquad ((n/g)R)^\perp=gR=aR.
\]
This also covers $a=0$, with $g=n$. Replacing $A$ by $UAV$, where $U,V$
are unimodular, transforms both sides of \eqref{eq:matrix-annihilator}
by right multiplication by $V$.
Thus the diagonal calculation proves \eqref{eq:matrix-annihilator} for every rectangular matrix.

Let $Z_{J,n}$ have columns $z_i$, and choose a matrix $W_{J,n}$
whose columns generate $H_J$. Then $K_{J,n}$ is the projection onto
the first $|J|$ coordinates of the kernel of
\[
 \mathcal A_{J,n}=
 \begin{pmatrix}
      \mathbf1_J&0\\
      Z_{J,n}&-W_{J,n}
 \end{pmatrix}.
\]
For each fixed basis row $\lambda\in\Lambda_J$ and all sufficiently
large $n$, the row $(\lambda,0)$ annihilates this kernel.
By \eqref{eq:matrix-annihilator},
\[
 (\lambda,0)=(b,\gamma)\mathcal A_{J,n},
 \qquad
 \lambda_i=b+\gamma z_i,\quad \gamma W_{J,n}=0
\]
in $R$. Thus $f(z)=\gamma z$ satisfies \eqref{eq:affine}.

If $F_J$ is a fixed basis matrix of $\Lambda_J$ and $A_{J,n}$ has
columns $(1,z_i)$, these representations give
$F_J\equiv C_{J,n}A_{J,n}\pmod n$, with inner dimension $r+1$.
By Cauchy--Binet, every $(r+2)$-minor of $F_J$ is divisible by
unbounded $n$. These fixed integer minors are therefore zero, proving
$\operatorname{rank}\Lambda_J\le r+1$. All chosen representations
hold simultaneously, since there are only finitely many basis rows.
\end{proof}

\begin{lemma}\label{lem:allnine}
For all sufficiently large odd integers $n$, if $B\subset C_n^3$ is an $n$-hollow set of cardinality nine, then
\[
                     (m-1)\pi_m(B)=C_m^3
                  \quad\text{for every }m\mid n,\ m>1.
\]
\end{lemma}
\begin{proof}
Put $T=\operatorname{conv}\{(0,0),(2,0),(0,2)\}$ and $\mathcal D=T\cap\Z^2$. We first establish the intermediate conclusion of \cite[proof of Proposition 2.1]{HZ2}: for all sufficiently large odd $n$, there is an affine map $\varphi:C_n^3\to C_n^2$ such that
\begin{equation}\label{eq:triangle-image}
 \varphi(B)\subset\mathcal D\bmod n,
 \qquad
 \{(0,0),(2,0),(0,2)\}\bmod n\subset\varphi(B).
\end{equation}
Suppose that this fails along odd integers $n\to\infty$, and write $B=\{b_1,\ldots,b_9\}$. Apply Lemma~\ref{lem:affine-model} with $E=[1,9]$, $z_i=b_i$ and $H_i=0$. The lattice $\Lambda_E$ has rank $d+1\le4$. Its all-one row is primitive, so choose a basis beginning with that row and write the columns as $(1,v_i)$, with $v_i\in\Z^d$. Equation~\eqref{eq:affine} gives affine maps
\[
 \psi_n(x)=a_n+L_nx:C_n^3\longrightarrow C_n^d,
 \qquad \psi_n(b_i)=v_i\bmod n.
\]
The fixed polytope $P=\operatorname{conv}\{v_1,\ldots,v_9\}$ is full-dimensional, because the basis rows are independent.

\claim{1} \emph{The polytope $P$ has no interior lattice point. Moreover, $d\in\{2,3\}$, and if $d=2$, then $P$ is lattice equivalent to $T$.}

If $w\in\operatorname{int}(P)\cap\Z^d$, choose $x_i>0$ such that
\[
             \sum_i x_i=1,\qquad \sum_i x_iv_i=w.
\]
For the chosen basis matrix $F_E$, this says $F_Ex=(1,w)\in\Z^{d+1}$. Lemma~\ref{lem:affine-model}\textup{(iii)} gives kernel representatives $k_i$ with $k_i/n\to x_i$. Consequently, for large $n$,
\[
 1\le k_i<n,\qquad \sum_i k_i\in n\Z,
 \qquad \frac1n\sum_i k_i\longrightarrow1.
\]
Thus $\sum_i k_i=n$ and $\sum_i k_ib_i=0$, contradicting hollowness. This also excludes $d=0$.

If $P$ has width one, an integral affine form takes the values $0,1$ on its vertices. Composing with $\psi_n$ places $B$ in two fibres. The corresponding homomorphism onto $C_n$ is surjective, because two attained values differ by one. Each fibre is a translate of $C_n^2$ and contains at most four elements of $B$ by Reiher's theorem, a contradiction. A lattice interval without interior lattice points has width one, so $d\ne1$. The classification of lattice polygons without interior lattice points recalled in \cite[Section 2]{HZ2} now gives the last assertion.

\claim{2} \emph{If $d=3$, then the $v_i$ are nine distinct vertices of $P$, and the relative interior of every facet contains no point of its vertex lattice.}

Choose three independent differences $v_{i_j}-v_{i_0}$, and let $V$ be the matrix with these columns. Put $D=|\det V|>0$, and let $R_n$ have columns $b_{i_j}-b_{i_0}$. Then
\[
 L_nR_n\equiv V\pmod n,
 \qquad \det(L_n)\det(R_n)\equiv\pm D\pmod n.
\]
If integers $u_i$ satisfy $\sum_i u_i=0$ and $\sum_i u_iv_i=0$, then $z=\sum_i u_ib_i$ satisfies
\[
 L_nz=\sum_i u_i(v_i-a_n)=0.
\]
The adjugate identity therefore gives
\[
 Dz=\pm\det(R_n)\det(L_n)z
    =\pm\det(R_n)\operatorname{adj}(L_n)L_nz=0.
\]
Consequently, every family of integers $u_i$ satisfying
$\sum_i u_i=0$ and $\sum_i u_iv_i=0$ also satisfies
\begin{equation}\label{eq:model-relation}
                         D\sum_i u_ib_i=0.
\end{equation}

A repeated model point or a point which is not a vertex gives integers $s>0$ and $a_j\ge0$ such that
\[
            sv_i=\sum_{j\ne i}a_jv_j,
            \qquad \sum_{j\ne i}a_j=s.
\]
For $n>Ds$, the sequence with $n-Ds$ copies of $b_i$ and $Da_j$ copies of $b_j$ has length $n$ and sum
\[
 (n-Ds)b_i+D\sum_{j\ne i}a_jb_j
       =nb_i+D\left(\sum_{j\ne i}a_jb_j-sb_i\right)=0
\]
by \eqref{eq:model-relation}. It is nonconstant, a contradiction. Hence all nine model points are distinct vertices.

Now let $I$ index the vertices of a facet, and suppose that $w$ lies in its relative interior and its vertex lattice. There are integers $\beta_i$, positive integers $\alpha_i$, and an integer $q>0$ such that
\[
 \begin{aligned}
 \sum_{i\in I}\beta_i&=1,&\qquad
 \sum_{i\in I}\beta_iv_i&=w,\\
 \sum_{i\in I}\alpha_i&=q,&
 \sum_{i\in I}\alpha_iv_i&=qw.
 \end{aligned}
\]
Extending $u_i=\alpha_i-q\beta_i$ by zero off $I$ gives
$\sum_i u_i=0$ and $\sum_i u_iv_i=0$, so \eqref{eq:model-relation} applies.
Put
\[
 t=\left\lfloor\frac{n}{Dq}\right\rfloor,
 \qquad \rho=n-tDq\in[0,Dq-1],
\]
\[
 c_i=n\beta_i+tD(\alpha_i-q\beta_i)
              =tD\alpha_i+\rho\beta_i.
\]
These integers have total $n$ and give a zero sum, since
\[
 \begin{aligned}
 \sum_{i\in I}c_i&=tDq+\rho=n,\\
 \sum_{i\in I}c_ib_i
   &=n\sum_{i\in I}\beta_ib_i
       +tD\sum_{i\in I}(\alpha_i-q\beta_i)b_i=0.
 \end{aligned}
\]
Moreover,
\[
 c_i\ge tD\alpha_i-(Dq-1)|\beta_i|>0
\]
for all sufficiently large $n$. This is again a nonconstant zero sum of length $n$, proving Claim~2.

Claims~1 and~2, together with \cite[Lemma 2.2]{HZ2} in dimension three, provide an integral affine map $\theta$ taking $P$ onto $T$. Every vertex of $T$ is the image of some $v_i$. Let $\theta_n$ be the reduction of $\theta$ modulo $n$. Then $\varphi=\theta_n\circ\psi_n$ satisfies \eqref{eq:triangle-image}, a contradiction. This establishes the structural assertion using only hollowness.

For sufficiently large odd $n$, choose such a $\varphi$ and let $m\mid n$, $m>1$. Reducing its coefficients modulo $m$ gives an affine map $\varphi_m$ with
\[
                         \varphi_m\circ\pi_m=\pi_m\circ\varphi.
\]
Lemma~\ref{lem:reduction} says that $\pi_m(B)$ is an $m$-hollow set of cardinality nine. Since $m\ge3$ is odd, its image under $\varphi_m$ is contained in $\mathcal D\bmod m$ and still contains the three distinct corners. Lemma 2.3 of \cite{HZ2}, valid for every odd modulus at least three, gives $(m-1)\pi_m(B)=C_m^3$.
\end{proof}

\begin{lemma}\label{lem:nearnine}
Let $n$ tend to infinity through odd integers. Let $U_n$ be a sequence over $C_n^3$ with no zero-sum subsequence of length $n$ and $\liminf_{n\to\infty}|U_n|/n\ge8.991$. Then, for all sufficiently large $n$ in this sequence, there is an $n$-hollow set $B\subset C_n^3$ of cardinality nine such that every $b\in B$ occurs more than $0.94n$ times in $U_n$.
\end{lemma}
\begin{proof}
We adapt \cite[Theorem 4.2]{HZ2}, verifying the hypotheses that depend on the initial length. Suppose that the assertion fails along a subsequence. Since $|U_n|\le s_3(n)=O(n)$, the decomposition in \cite[Lemma 3.1]{HZ2}, with $\eps=10^{-4}$, gives disjoint subsequences $U_i$, indexed by a fixed finite set $E$, such that, after a further subsequence,
\[
 |U_i|/n\longrightarrow d_i>0,
 \qquad \sum_{i\in E}d_i\ge8.991-10^{-4}>8.99.
\]
There are cosets $z_i+H_i$ containing $\supp(U_i)$ and integers $h_i=o(n)$ for which
\begin{equation}\label{eq:middle-sums}
 \Sigma_t(U_i)=tz_i+H_i
       \qquad(h_i\le t\le |U_i|-h_i).
\end{equation}
If $d_i>1$, then $t=n$ lies in this range for large $n$ and $\Sigma_n(U_i)=H_i$ contains zero. Hence $d_i\le1$. Choose fixed numbers $0<c_i<d_i$ with $\sum_i c_i=8.99$.

Apply Lemma~\ref{lem:affine-model} to these cosets, and let $F_J$ be a basis matrix of the resulting lattice $\Lambda_J$. The lattices are fixed, are compatible under restriction, contain the all-one rows, and satisfy \eqref{eq:affine} simultaneously for all sufficiently large $n$.

\claim{1} \emph{Let $x=(x_i)_{i\in E}$ be a probability vector and put
$J=\supp(x)$. If $F_Jx_J$ is integral, then}
\begin{equation}\label{eq:simplex}
                    x_i\ge c_i\qquad\text{for some }i\in J.
\end{equation}

Suppose otherwise, so $0<x_i<c_i<d_i\le1$ on $J$. Lemma~\ref{lem:affine-model}\textup{(iii)} gives kernel representatives $k_i$ satisfying $k_i/n\to x_i$. Since $\sum_i k_i/n$ is an integer tending to one, we have $\sum_i k_i=n$ for large $n$. The strict inequalities and $h_i=o(n)$ also give
\[
                     h_i\le k_i\le |U_i|-h_i.
\]
Equation~\eqref{eq:middle-sums} and the definition of $K_{J,n}$ yield
\[
 \sum_{i\in J}\Sigma_{k_i}(U_i)
       =\sum_{i\in J}k_iz_i+H_J=H_J.
\]
Since the $U_i$ are disjoint, a representation of zero in this sumset gives an $n$-term zero sum in $U_n$, a contradiction.

Thus \eqref{eq:affine} and~\eqref{eq:simplex} are exactly the conditions (4.1) and (4.2) used in \cite{HZ2}, with the same total $\sum_i c_i=8.99$. Lemma 4.1 there supplies nine pairwise disjoint nonempty classes $L\subset E$ such that
\[
                  c(L):=\sum_{i\in L}c_i>0.94,
\]
and every row of every $F_J$ is constant on $J\cap L$. Denote this family by $\mathcal L$. For each $L\in\mathcal L$, choose $a_L\in\{z_i:i\in L\}$ and put
\[
 V_L=\sum_{i\in L}H_i+\langle z_i-a_L:i\in L\rangle.
\]

\claim{2} \emph{There are no subfamily $\mathcal I\subset\mathcal L$ with $|\mathcal I|\ge2$ and positive integers $m_L$ such that}
\begin{equation}\label{eq:forbidden}
 \sum_{L\in\mathcal I}m_L=n,
 \qquad
 \sum_{L\in\mathcal I}m_La_L\in\sum_{L\in\mathcal I}V_L.
\end{equation}

First we may assume $m_L\le2n/3$ for all $L$. If $m_{L_0}>2n/3$, put
\[
 s=n-m_{L_0},\qquad k=\left\lceil\frac{n}{3s}\right\rceil,
 \qquad
 m'_L=\begin{cases}km_L,&L\ne L_0,\\ n-ks,&L=L_0.\end{cases}
\]
The inequalities $0<s<n/3$ give
\[
 \frac n3\le ks<\frac n3+s<\frac{2n}3.
\]
Thus all $m'_L$ are positive and at most $2n/3$, and their sum is $n$. Moreover, in $C_n^3$,
\[
 \sum_Lm'_La_L
   =k\sum_Lm_La_L+(1-k)na_{L_0}
   =k\sum_Lm_La_L\in\sum_LV_L.
\]
Replacing the coefficients by $m'_L$ proves the reduction.

Set $J=\bigcup_{L\in\mathcal I}L$ and define
\[
 x_i=\frac{m_Lc_i}{nc(L)}\quad(i\in L\in\mathcal I),
 \qquad x_i=0\quad(i\notin J).
\]
The choice distributes the mass $m_L/n$ within $L$ in proportion to the $c_i$. In particular,
\[
 \sum_{i\in E}x_i
    =\sum_{L\in\mathcal I}\frac{m_L}{nc(L)}\sum_{i\in L}c_i=1,
\]
and, for $i\in L$,
\[
 0<\frac{x_i}{c_i}=\frac{m_L}{nc(L)}
        \le\frac{2}{3c(L)}<1.
\]
Let $\lambda$ be a row of $F_J$, and write $\lambda_L$ for its common integer value on $L$. Choose $i_L\in L$ with $z_{i_L}=a_L$. Its representation in \eqref{eq:affine} gives
\[
 f(z_i-a_L)=\lambda_i-\lambda_{i_L}=0\quad(i\in L)
\]
in $C_n$. Since $f(H_J)=0$, it follows that $f(V_L)=0$. Therefore
\[
 \sum_{L\in\mathcal I}m_L\lambda_L
   \equiv nb+f\!\left(\sum_{L\in\mathcal I}m_La_L\right)
   \equiv0\pmod n.
\]
On the other hand,
\[
 \lambda\cdot x_J
    =\sum_{L\in\mathcal I}
        \lambda_L\frac{m_L}{nc(L)}\sum_{i\in L}c_i
    =\frac1n\sum_{L\in\mathcal I}m_L\lambda_L\in\Z.
\]
This holds for every row of $F_J$, so $F_Jx_J$ is integral while $x_i<c_i$ on $J$, contradicting Claim~1.

\claim{3} \emph{The centres $a_L$ are distinct and form an $n$-hollow set, and $V_L=0$ for every $L\in\mathcal L$.}

Coincident centres give \eqref{eq:forbidden} with coefficients $1,n-1$. A nonconstant zero sum of $n$ centres also gives such a relation. Hence the centres form an $n$-hollow set $A$ of cardinality nine.

Suppose that $0\ne v\in V_L$. Lemma~\ref{lem:allnine} with $m=n$ supplies nonnegative integers $r_M$ such that
\[
 \sum_{M\in\mathcal L}r_M=n-1,
 \qquad \sum_{M\in\mathcal L}r_Ma_M=-(a_L+v).
\]
Some $r_M$ with $M\ne L$ is positive, since otherwise $(n-1)a_L=-(a_L+v)$ would give $v=0$. Put $m_L=r_L+1$ and $m_M=r_M$ for $M\ne L$, and retain their positive support $\mathcal I$. Then $|\mathcal I|\ge2$ and
\[
 \sum_{M\in\mathcal I}m_M=n,
 \qquad \sum_{M\in\mathcal I}m_Ma_M
      =a_L-(a_L+v)=-v\in V_L\subset\sum_{M\in\mathcal I}V_M,
\]
contrary to Claim~2. Thus $V_L=0$.

It follows that $H_i=0$ and $z_i=a_L$ for every $i\in L$, so all terms of these $U_i$ equal $a_L$. Their total multiplicity satisfies
\[
 \frac1n\sum_{i\in L}|U_i|
      \longrightarrow\sum_{i\in L}d_i>c(L)>0.94.
\]
The $n$-hollow set of centres therefore contradicts the chosen subsequence, completing the proof.
\end{proof}

\begin{proposition}\label{prop:stable}
Let $n$ be sufficiently large and odd, and let $S$ be a labelled sequence over $C_n^3$ of length $L\ge8.994n$ having no zero-sum subsequence of weight $n$. Then there is an $n$-hollow set $B\subset\supp(S_1)$ of cardinality nine such that
\begin{equation}\label{eq:rank-three-stability}
                         L+e\le9(n-1),
\end{equation}
where $e$ counts the positions outside $\{(b,1):b\in B\}$.

In particular, if an ordinary sequence $S\in\F(C_n^3)$ has length at least $8.994n$ and has no zero-sum subsequence of cross number one, then $B$ can be chosen so that every $b\in B$ has order $n$ and
\[
                 \sum_{x\notin B}\vv_x(S)\le9(n-1)-|S|.
\]
\end{proposition}
\begin{proof}
Suppose that labelled counterexamples exist along odd integers $n\to\infty$. We have $\lambda(1)=W_3=9$ and $L\le F_3(n)=9n+o(n)$, so $(L-9n)_+=o(n)$. The odd case of \eqref{eq:quantitative-concentration}, with $b=1$, gives
\[
 M\le\frac{(9n-L)_+}{2}+o(n)
      =\frac{9n-L}{2}+o(n).
\]
Consequently,
\[
 x_1=L-M\ge\frac{3L-9n}{2}-o(n)
                \ge8.991n-o(n).
\]
Thus $\liminf x_1/n\ge8.991$, exactly the hypothesis of Lemma~\ref{lem:nearnine}. That lemma supplies an $n$-hollow set $B$ of cardinality nine, each element occurring more than $0.94n$ times in $S_1$. Lemma~\ref{lem:allnine} supplies the covering hypothesis at every divisor. The conclusion of Lemma~\ref{lem:deficit} is exactly \eqref{eq:rank-three-stability}, a contradiction.

For the ordinary sequence, give each term $x$ the label $n/\ord(x)$. Every element of $B\subset\supp(S_1)$ then has order $n$, and the exceptional positions are exactly the terms outside $B$.
\end{proof}

\begin{proof}[Proof of Theorem~\ref{thm:main}\textup{(ii)}]
For sufficiently large odd $n$, we have $9(n-1)\ge8.994n$. Proposition~\ref{prop:stable} therefore gives $F_3(n)\le9(n-1)$. Together with \eqref{eq:sandwich} and Lemma~\ref{lem:product}, this yields
\[
                 \T(C_n^3)=\s(C_n^3)=9n-8.
\]
If a labelled sequence has length $9(n-1)$ and no zero-sum subsequence of weight $n$, equality in \eqref{eq:rank-three-stability} forces $e=0$. Its nine multiplicities are at most $n-1$ and sum to $9(n-1)$, so all equal $n-1$. Applying the labels $n/\ord(x)$ proves the required necessity. Conversely, if every element of an $n$-hollow set $B$ has order $n$, then a subsequence of $\prod_{b\in B}b^{n-1}$ has cross number one precisely when it has length $n$. Hollowness proves sufficiency.
\end{proof}

\appendix
\section{A bound for arbitrary exponents in rank two}\label{sec:app}

The following estimate does not use Property D. Its finite arithmetic
is included explicitly.

\begin{proposition}\label{prop:209}
For every integer $n\ge2$,
\[
 \T(C_n^2)\le F_2(n)+1
       \le4n-3+\left\lfloor\frac{2(n-1)}{209}\right\rfloor.
\]
\end{proposition}
\begin{proof}
Put $e(n)=F_2(n)-4(n-1)\ge0$ and $C=4+2/209$. Suppose that $n$
is the smallest integer with $e(n)>2(n-1)/209$, and choose a sequence
attaining $F_2(n)$. Since $x_1\le4(n-1)$, we have $M\ge e(n)$.
Lemma~\ref{lem:counts} gives $H(n)>1$ and
$M\le2k\tau(n)$, where $k=\omega(n)$.
For $k\ge7$ we have
\[
                    2k\tau(n)<\frac{2(n-1)}{209}.
\]
Indeed, this holds at the product $510510$ of the first seven primes;
the quotient $(n-1)/\tau(n)$ increases when any prime or exponent is
increased, and adjoining a larger prime preserves the inequality.
This contradicts $M\ge e(n)>2(n-1)/209$. Hence $3\le k\le6$.
The condition $H(n)>1$ now also forces $n$ to be even.

\smallskip
\noindent\emph{Reducing to finitely many exponent patterns.}
Let $p_i$ be the $i$th prime, beginning with $p_1=2$, and put
\[
 a=v_2(n),\qquad b=\Omega(n)-a,\qquad
 h=H(n)-1/2,\qquad h_k=\sum_{i=2}^k\frac1{p_i}.
\]
Thus $1/2<h\le h_k<1$. By \eqref{eq:tail} with $p=2$,
\[
 \frac{2(n-1)}{209}(1-h)<(1-h)M<4b.
\]
Every additional odd prime factor beyond the $k-1$ distinct odd
primes is at least $3$. Therefore
\begin{equation}\label{eq:cut}
 L_{k,b,a}:=2^{a-1}3^{b-k+1}\prod_{i=1}^kp_i
   \le n<1+\frac{418b}{1-h}
   \le1+\frac{418b}{1-h_k}.
\end{equation}
Here
\[
 h_3=\frac8{15},\quad h_4=\frac{71}{105},\quad
 h_5=\frac{886}{1155},\quad h_6=\frac{12673}{15015}.
\]
For fixed $k$, the lower bound doubles when $a$ increases by one
and triples when $b$ increases by one, whereas the upper bound is
linear in $b$. Comparing these bounds gives precisely the rows and
the values of $a_{\max}$ in Table~\ref{tab:bounds}; there is no row
with $k=6$. For example, when $(k,b)=(3,2)$,
$30\cdot2^{a-1}<12547/7$, so $a\le6$.

\smallskip
\noindent\emph{A recurrence for the excess.}
We next bound $e(n)$ for all integers with these patterns, without
assuming that they are minimal counterexamples. If $H(n)\le1$, then
$e(n)=0$ by Proposition~\ref{prop:smallH}. Otherwise put
\[
 D=e(n/2),\qquad V=\sum_{\substack{p\mid n\\p>2}}e(n/p),
 \qquad t=M-e(n),\qquad z=e(n)-D.
\]
Since $x_1=4(n-1)-t\le4(n-1)$, we have $t\ge0$.
Using $s_2(p)=4(p-1)$, inequality \eqref{eq:one} becomes
\begin{align*}
 4(n-1)-t+pX_p
 &\le p\bigl(4(n/p-1)+e(n/p)\bigr)+4(p-1)\\
 &=4(n-1)+p e(n/p).
\end{align*}
Thus $X_p\le\lfloor t/p\rfloor+e(n/p)$. Sum over the prime
divisors of $n$, use $M\le\sum_pX_p$, and cancel $D$ to obtain
\begin{equation}\label{eq:zt}
                    t+z\le\sum_{p\mid n}\lfloor t/p\rfloor+V.
\end{equation}

Put $J=\sum_{d>1}(\omega(d)-1)x_d$, so that
$\sum_{p\mid n}X_p=M+J$. In \eqref{eq:all} with $p=2$, the odd
prime-power labels contribute at most $4b$. The other odd labels
contribute at most $J$, since each has at least two prime divisors.
Consequently
\[
                         X_2\le2D-e(n)+4b+J.
\]
For the odd primes, the preceding compression estimate gives
$\sum_{p>2}X_p\le ht+V$. Adding these bounds yields
\begin{align*}
 M+J&\le2D-e(n)+4b+J+ht+V,\\
 t+e(n)&\le2D-e(n)+4b+ht+V.
\end{align*}
Since $z=e(n)-D$, this is
\begin{equation}\label{eq:tcap}
                         (1-h)t\le4b+V-2z.
\end{equation}

To eliminate $t$, first discard the floors in \eqref{eq:zt}:
$z\le(h-1/2)t+V$. Both $1-h$ and $h-1/2$ are positive, so
\begin{align*}
 (1-h)z
 &\le(h-1/2)(1-h)t+(1-h)V\\
 &\le(h-1/2)(4b+V-2z)+(1-h)V.
\end{align*}
Rearranging gives
\[
 hz\le4b(h-1/2)+V/2,
 \qquad z\le4b+\frac{V-4b}{2h}.
\]
If $V\le4b$, the last expression increases with $h$, so we may
replace $h$ by $h_k$. If $V\ge4b$, it is at most $V$, because
$2h>1$. As $e(n)=D+z$ is an integer, we have proved
\begin{equation}\label{eq:rec}
 e(n)\le D+\left\lfloor
       \max\left\{V,\ 4b+\frac{V-4b}{2h_k}\right\}\right\rfloor.
\end{equation}

For $(k,b)=(4,3)$, the floors give a useful improvement. The row
$(3,2)$ below gives $V=0$. If $z\ge3$, then \eqref{eq:tcap} implies
$t\le6/(1-h_4)<19$. For $0\le t\le17$, \eqref{eq:zt} gives
\[
             z\le(h_4-1/2)t\le\frac{37\cdot17}{210}<3.
\]
For $t=18$, its right-hand floor sum is at most
$9+6+3+2=20<18+3$. Both alternatives are impossible, so $z\le2$.

\begin{table}[htbp]
\centering
\caption{Upper bounds for $V$ and $e(n)$, in order of increasing
$a$ from $1$ to $a_{\max}$.}\label{tab:bounds}
\smallskip
\setlength{\tabcolsep}{10pt}
\renewcommand{\arraystretch}{1.12}
\begin{tabular}{cccll}
\hline
$k$ & $b$ & $a_{\max}$ & $V$ & $e(n)$\\
\hline
3&2&6& $0,0,0,0,0,0$ & $0,0,0,0,0,0$\\
3&3&5& $0,0,0,0,0$ & $0,0,0,0,0$\\
3&4&4& $0,0,0,0$ & $1,2,3,4$\\
3&5&3& $2,4,6$ & $3,8,14$\\
3&6&2& $6,16$ & $7,23$\\
4&3&5& $0,0,0,0,0$ & $2,4,6,8,10$\\
4&4&4& $2,4,6,8$ & $5,12,20,30$\\
4&5&2& $11,26$ & $13,39^{*}$\\
4&6&1& $39$ & $39$\\
5&4&2& $8,16$ & $10,26$\\
5&5&1& $25$ & $25$\\
\hline
\end{tabular}
\end{table}

\smallskip
\noindent\emph{Verifying the table and finishing the proof.}
Write $E_{k,b}(a)$ for the bounds in the last column. Use zero when
$a=0$ or $k\le2$, since $H(n)\le1$ in those cases in the ranges
under consideration. The bound for $D$ is $E_{k,b}(a-1)$.
If exactly $j$ odd prime divisors have exponent at least two, then
division by one of these primes preserves $k$ and decreases $b$ by
one. Division by any other odd prime decreases both $k$ and $b$ by
one. Hence
\[
 V\le jE_{k,b-1}(a)+(k-1-j)E_{k-1,b-1}(a),
 \qquad 0\le j\le\min\{k-1,b-k+1\}.
\]
Terms with zero coefficient are omitted. Taking the maximum over
$j$ and applying \eqref{eq:rec}, with the improvement for $(4,3)$,
gives every entry by induction on $b$ and then on $a$.
For example, at $(k,b,a)=(4,4,2)$ we have $D\le5$ and $V\le4$,
and therefore
\[
 e(n)\le5+\left\lfloor16-\frac6{h_4}\right\rfloor
       =5+\left\lfloor\frac{506}{71}\right\rfloor=12.
\]

Every table entry satisfies
$E_{k,b}(a)\le2(L_{k,b,a}-1)/209$ except the starred entry
$(k,b,a)=(4,5,2)$. There are exactly two possibilities there.
If $j=2$, then
\[
              n\ge4\cdot3^2\cdot5^2\cdot7=6300,
              \qquad 39\le\frac{2(n-1)}{209}.
\]
If $j=1$, then $V\le12+2\cdot2=16$, and \eqref{eq:rec} gives
\[
 e(n)\le13+\left\lfloor20-\frac2{h_4}\right\rfloor
       =13+\left\lfloor\frac{1210}{71}\right\rfloor=30
       \le\frac{2(n-1)}{209},
\]
where $n\ge3780$. Thus every remaining case contradicts
$e(n)>2(n-1)/209$. The proposition follows.
\end{proof}

\enlargethispage{2\baselineskip}
\medskip
\noindent\textbf{Statement of AI.}
During the preparation of this work, the authors used ChatGPT to check
arguments, simplify the proofs, and revise the exposition. The authors
take full responsibility for the content of the paper.

\end{document}